\documentclass[11pt,a4paper]{article}
\usepackage[utf8]{inputenc}
\usepackage[T1]{fontenc}
\usepackage{lmodern}
\usepackage{amsmath,amssymb,amsthm,mathtools}
\usepackage[margin=2.6cm]{geometry}
\usepackage{enumitem}
\usepackage{booktabs}
\usepackage{array}
\usepackage{tikz}
\usepackage{placeins}
\usetikzlibrary{arrows.meta,calc}
\usepackage[hidelinks]{hyperref}

\theoremstyle{plain}
\newtheorem{theorem}{Theorem}[section]
\newtheorem{proposition}[theorem]{Proposition}
\newtheorem{lemma}[theorem]{Lemma}
\newtheorem{corollary}[theorem]{Corollary}
\theoremstyle{definition}
\newtheorem{definition}[theorem]{Definition}
\newtheorem{countermodel}[theorem]{Countermodel}
\newtheorem{example}[theorem]{Example}
\theoremstyle{remark}
\newtheorem{remark}[theorem]{Remark}

\newcommand{\Sk}{\mathsf{Sk}}
\newcommand{\Aut}{\operatorname{Aut}}
\newcommand{\rank}{\operatorname{rank}}
\newcommand{\supp}{\operatorname{supp}}
\newcommand{\spn}{\operatorname{span}}
\newcommand{\Sbar}{\overline{\Sigma}}
\newcommand{\Dbar}{\overline{\Delta}}
\newcommand{\rresp}{r_{\mathrm{resp}}}
\newcommand{\cE}{\mathcal E}
\newcommand{\cI}{\mathcal I}

\newcommand{\bA}{\mathbf A}
\newcommand{\bB}{\mathbf B}
\newcommand{\kb}{\bar\kappa}

\title{Spectral duality structures:\\ skeletons, axioms and the category of skeletons}
\author{J.~A.~Vega Coso\\
        \small IUFFyM, Universidad de Salamanca\\
        \small Salamanca, Spain\\
        \small \texttt{jantovc@gmail.com}}
\date{}

\begin{document}
\maketitle

\begin{abstract}
For a biased random walk on an interval with geometric resetting, the probability of exiting through a given end from the midpoint does not depend on the resetting rate, as shown in earlier work, and its value is $1/(1+\sqrt K)$ for a constant $K$ of the walk. We study the algebraic mechanism behind this invariance, the spectral duality structure. Its combinatorial part, the skeleton, is a finite set with an involution and a positive weight whose product at each pair of symmetric sites is $K$; the spectral part consists of two families of amplitudes related by a duality with a mode-independent weight. We derive these ingredients from the gambler's ruin model. The central result is a structure theorem for the initial distributions whose coupling functional, the abstract form of the exit probability, is insensitive to the spectral parameter: for a spectral realization, they are exactly the separatrix, a simplex of neutral distributions, and the dimension of the response is the rank of an explicit matrix. We also prove that the axioms are independent and determine the role of each, and that the skeletons form a symmetric monoidal category graded by $K$ and classified up to isomorphism. The product of two complete structures is complete, but that of two spectral realizations, with the spectral functions of two independent copies, can have a response rank smaller than its number of free orbits. The orientation of the response is not determined by the skeleton, the amplitudes or the spectral functions separately.
\end{abstract}


\section{Introduction}\label{sec:intro}

In many search and first-passage problems it is useful to interrupt a random process at random times and to resume it from a prescribed distribution. This procedure, stochastic resetting, introduced in \cite{EvansMajumdar2011} and extended to resetting to a random position drawn from a distribution in \cite{EvansMajumdar2011b}, has become a usual modelling tool \cite{EMS,PalReuveni2017,Reuveni2016}; for first-passage problems in general, see \cite{Redner2001,Bray2013}. Most of that literature studies first-passage times: in an interval with two absorbing ends \cite{PalPrasad2019}, for walks on one-dimensional lattices confined between two absorbing boundaries \cite{BonomoPal2021}, for the P\'olya walk reset at each step with a fixed probability \cite{GodrecheLuck2024}, for semi-deterministic discrete-time walks \cite{VillarroelMonteroVega2021}, absorbing Markov chains \cite{ChenLiHuang2022} and walks in discrete space and time \cite{DasGiuggioli2022}, with resetting to one or several nodes of a network \cite{Riascos2020,GonzalezRiascosBoyer2021,WangChenHuang2021}, with time-dependent resetting protocols \cite{Pal2016} and in the limit of frequent resetting \cite{LinnLawley2023}. The effect of resetting on the probability of reaching a given target, or a given end of an interval, was studied in \cite{PalPrasad2019,Belan2018,Villarroel2022,LinnLawley2024,PalEtAl2025}, also for several particles under global resetting \cite{Bressloff2026}, and exit probabilities from an interval for processes with jumps in \cite{Villarroel2023a,Villarroel2023b}. That effect is usually strong and depends on the model: resetting can make a mean first-passage time finite, change the optimal search strategy or change which end of a domain is reached first.

This paper starts from an exception. For a biased random walk on $\{0,\dots,a\}$ with $a$ even, absorbed at both ends and geometrically reset to its starting point, the ruin probability (absorption at $0$) starting from the midpoint does not depend on the resetting rate, nor on the resetting mechanism as long as it is independent of the walk and absorption occurs almost surely, and its value is the classical ruin probability without resetting, $1/(1+(p/q)^{a/2})$ \cite{PaperI}. This independence of the resetting mechanism is related to a classical property of the reset-free walk: from the midpoint, the duration of the game and the end at which it stops are independent \cite{Samuels1975}, and likewise for Brownian motion with drift \cite{Stern1977}. For resetting to several sites, a whole family of reset distributions has the same property \cite{PaperII,PaperIII}. Quantities that do not depend on the resetting protocol have also appeared in other settings: some laws are invariant, or keep their ordering, under every restart \cite{Vidmar2022}, and, in the model of \cite{ChenTangLi2026}, the splitting probability in an interval under resetting of finite duration coincides with the one for instantaneous resetting. For drifted Brownian motion reset to its starting point, the explicit interval exit probability of \cite{Abundo2025}, which also enters the study of extremes in \cite{GuoYanChen2024}, does not depend on the resetting rate when this point is the midpoint. A series of papers \cite{PaperI,PaperII,PaperIII,PaperIV,PaperV} studied this phenomenon and traced it back to an algebraic mechanism. The two exit channels have spectral representations whose amplitudes are related by the reflection of the interval and by a positive weight that does not depend on the spectral mode. Together with a balance condition on the initial distribution, this duality forces insensitivity, and the common value is $C^\ast=1/(1+\sqrt K)$, where $K$ is the product of the weights at two symmetric sites. In this paper we determine, for every spectral realization of this duality, all the reset distributions for which the exit probability does not depend on the resetting parameter (Theorem~\ref{thm:characterisation}) and the dimension of the response around them (Theorem~\ref{thm:rankM}), and we show that the sign of the response is not fixed by the structure (Section~\ref{sec:orientation}).

The papers \cite{PaperVI} and \cite{PaperVII} isolated the mechanism as a mathematical structure, the \emph{spectral duality structure} (SDS); the word duality refers here to the relation between the two exit channels, and not to the duality of Markov processes in the sense of \cite{JansenKurt2014}. The first one studied the class of all structures: operations, morphisms, the graded monoidal category and the classification, together with the response rank theorem. The second one studied the axioms of a single structure: their independence, the role of each one and the internal rigidity of an object. The present paper replaces both, which remain as preprints and will not be submitted to a journal. It develops the theory along a single line of argument, from the resetting problem to the structure and from there to the class, and it shares notation and conventions with \cite{PaperVIII}, which studies the semiring of isomorphism classes of skeletons.

\paragraph{Two levels.} The theory has two levels, and we keep them separate at all times. The \emph{skeleton} $(Z,\sigma,\kappa)$ is the combinatorial part: a finite set of sites, an involution and a weight with constant product on the orbits. It is the object of the category, of the classification and of the semiring of \cite{PaperVIII}, and the invariant $C^\ast$, the separatrix and the number of orbits are determined by it. A \emph{complete SDS} adds the spectral amplitudes, subject to a full rank condition and to the duality; a \emph{spectral realization} adds, in turn, spectral functions that satisfy two analytic hypotheses. The spectral realization carries the analytic content of the theory: the insensitivity of the coupling functional, the response rank and the orientation of the response. Realizability, the question of which objects carry such a structure, is a question about the passage from the first level to the second one; for one-dimensional diffusions, the restart laws that leave the exit probability invariant are studied in \cite{NewtonVegaB1}.

\paragraph{Results.}
\begin{enumerate}[leftmargin=*]
\item \emph{Where the structure comes from} (Section~\ref{sec:ruin}). Each ingredient of the definition is derived from the study of the gambler's ruin model, including the reason why the weight of the duality does not depend on the spectral mode.
\item \emph{What it predicts} (Sections~\ref{sec:insensitive} and~\ref{sec:rank}). A reduction lemma turns the insensitivity of a distribution, a functional identity in the spectral parameter, into a finite linear condition (Lemma~\ref{lem:reduction}). A structure theorem solves that condition for an arbitrary permutation of the sites and an arbitrary weight that does not vanish: the insensitive distributions are supported on unions of cycles balanced at a common level, and the level of a cycle is fixed by the geometric mean of the weight on it (Theorem~\ref{thm:master}). For a spectral realization, the insensitive distributions are exactly the separatrix, the set of the neutral distributions, which is a simplex of dimension $f+k-1$ (Theorem~\ref{thm:characterisation}). The dimension of the response of the coupling functional around the separatrix is the rank of an explicit matrix (Theorem~\ref{thm:rankM}), equal to the number $k$ of non-trivial orbits for a spectral realization, and the same matrix decides whether the separatrix is the whole level set of $C^\ast$ (Theorem~\ref{thm:levelset}).
\item \emph{Why these axioms} (Section~\ref{sec:axioms}). The axioms of the skeleton are independent; for a complete SDS, finiteness follows from the full rank condition, and the five remaining conditions are independent (Theorem~\ref{thm:independence}). Each condition has an identifiable role, which is not always the one suggested by the original derivation: the mechanism of insensitivity needs neither the involution nor the pointwise condition on the product (Sections~\ref{subsec:A4}--\ref{subsec:B2}).
\item \emph{The class} (Section~\ref{sec:category}). The skeletons, with the empty skeleton admitted, form a symmetric monoidal category graded by the degree $K$. In each degree it has finite colimits, pullbacks, equalizers and binary products, but no terminal object (Proposition~\ref{prop:limits}). The skeletons are classified up to isomorphism by the degree, the number of fixed points and the multiset of the ratios of the orbits (Theorem~\ref{thm:classification}). The product of two complete SDS is complete; on the contrary, for spectral realizations, the product depends on the choice of the spectral functions. For two independent copies of realizations of resolvent type, as in the walks, the spectral functions of the product are linearly dependent as soon as the factors have enough modes, their response rank is bounded by the number of modes of the factors and can be strictly smaller than their number of free orbits (Proposition~\ref{prop:product-complete}, Example~\ref{ex:9-12}); for the synchronous product, the spectral functions remain independent for generic spectra (but not for the walks of Section~\ref{sec:ruin}, whose spectrum is symmetric).
\item \emph{Inside one skeleton} (Section~\ref{sec:rigidity}). A single skeleton is rigid: a compatible binary operation forces the weight to be constant, the abelian group structures compatible with the involution satisfy an exact arithmetic condition, and the quotients and the automorphisms are computed from the data of the classification.
\item \emph{Geometry and orientation} (Sections~\ref{sec:geometry} and~\ref{sec:orientation}). The separatrix is totally geodesic for the Fisher--Rao metric and affine for the Aitchison structure of the simplex. In the two-site case, for arbitrary weights and amplitudes, we determine exactly when the analytic and the geometric criteria for the sign of the response agree (Theorem~\ref{thm:orient}). With the same skeleton and the same spectral functions, they agree for all values of the parameter in the gambler's ruin with $a=3$ and $p=\tfrac12$ and they agree for none with identity amplitudes, so that the orientation is not determined by any of the three layers.
\end{enumerate}

\paragraph{What the framework is for.} The skeleton alone determines $C^\ast$, the separatrix and the number of orbits, and for a spectral realization the response rank is the number of free orbits (Theorems~\ref{thm:characterisation} and~\ref{thm:rankM}). Every skeleton admits such data (Proposition~\ref{prop:complete}, with, for instance, $h_j(\gamma)=\gamma^{j-1}$), so the question of which processes carry the structure is whether a given process, through its own spectral data, induces a spectral realization. When it does, the insensitive distributions, their common value and the dimension of the response are known without further computation. This realizability question is the subject of another paper; the present one fixes the framework in which it can be posed.

\paragraph{Relation to \cite{PaperVI,PaperVII,PaperVIII}.} Bringing the two papers together has not been only a matter of order: when the theory was developed along a single line, changes of two kinds appeared. Some widen the scope. The empty skeleton is admitted, which gives the category its initial object, its pullbacks, its equalizers and its binary products, and gives the semiring of \cite{PaperVIII} its zero; condition (A1) is reduced to finiteness, which is independent for skeletons and follows from full rank for complete structures; and the structure theorem is proved for real weights that do not vanish, which shows precisely what positivity contributes. Others correct or complete what was there. The hypothesis on the spectral functions that the response rank theorem needs becomes part of the notion of spectral realization, and it turns out to be exactly the one that fails in the product of two independent copies of realizations of resolvent type; the orientation theorem is extended from the case of unit weights and identity amplitudes to all two-site structures; and the coherence of the monoidal structure is proved in full. Thus all the results of \cite{PaperVI} and \cite{PaperVII} are here, some of them corrected or strengthened. With \cite{PaperVIII} the relation is one of division of the work. The language of $C_2$-sets, the separatrix as a simplex and the canonical neutral distribution appear in both papers, but there they serve the arithmetic of the semiring, which we do not repeat. What is proper to this one is the spectral level: the structure theorem and the characterization of neutrality, the response rank and the $C^\ast$-level set, the analysis of each axiom, the products of spectral realizations, the geometry of the separatrix and the orientation of the response.

\paragraph{Notation.} We follow that of \cite{PaperVIII}. A skeleton has $m=|Z|$ sites, $f$ fixed points and $k$ non-trivial orbits (also called free orbits), so that $m=2k+f$, and $\nu=f+k$ is the total number of orbits. The spectral modes are indexed by $j=1,\dots,N$, the spectral parameter is $\gamma\in(0,1)$ and we write $t=1-\gamma$; the ratio $t_O$ of an orbit, introduced in Section~\ref{sec:definitions}, always carries its subscript, or appears as the value of a ratio, and should not be confused with $t$. The reader coming from \cite{PaperVI,PaperVII} will find some symbols changed, so that they do not clash with these: the mode index is $j$ (formerly $\nu$), the spectral functions are $h_j$ (formerly $f_\nu$), the ratio of an orbit is $t_O=|\log r_z|$ (there this name was given to the quotient $r_z$ of Section~\ref{sec:definitions}), the geometric mean of the weight on a cycle is $\kb_O$ ($g_O$ in \cite{PaperVII}) and the category of skeletons is $\Sk$ ($\mathsf{SDS}$ in \cite{PaperVI}).

\paragraph{Organization.} Section~\ref{sec:ruin} derives the structure from the gambler's ruin model. Section~\ref{sec:definitions} gives the definitions. Sections~\ref{sec:insensitive} and~\ref{sec:rank} prove the structure theorem, the characterization of neutrality and the response rank theorem. Section~\ref{sec:axioms} proves the independence of the axioms and determines their role. Section~\ref{sec:category} studies the category of skeletons, Section~\ref{sec:rigidity} the internal structure of one skeleton, Section~\ref{sec:geometry} the geometry of the separatrix and Section~\ref{sec:orientation} the orientation of the response. Section~\ref{sec:conclusions} gathers the conclusions, and Appendix~\ref{app:isolated} contains the proof of Proposition~\ref{prop:isolated}.

\section{From the gambler's ruin to the axioms}\label{sec:ruin}

In this section we derive the spectral duality structure from the simplest model in which it appears, the gambler's ruin with geometric resetting. The formulas are elementary, and their purpose is to show where each ingredient of the definitions of Section~\ref{sec:definitions} comes from.

\paragraph{The model.} Let $p\in(0,1)$, $q=1-p$ and $a\ge3$. A walker on $\{0,1,\dots,a\}$ takes a step to the right with probability $p$ and a step to the left with probability $q$, and it is absorbed at $0$ (ruin) and at $a$. The interior sites form the set $Z=\{1,\dots,a-1\}$, with $m=a-1$ sites. Let $P$ be the substochastic matrix of the walk on $Z$, and let $e^{(0)}=q\,\delta_1$ and $e^{(a)}=p\,\delta_{a-1}$ be the one-step absorption vectors. Geometric resetting with parameter $\gamma\in(0,1)$ means that, before each step, with probability $\gamma$ the walker is returned to a site drawn according to a reset distribution $\pi$ on $Z$, from which it starts again; we write $t=1-\gamma$.

Between two resets, the walk is an absorbed walk that survives each step with probability $t$. Its probabilities of absorption at $0$, and of absorption at either of the ends, before the next reset, starting from $z$, are \cite[Section~1.3]{Norris1997}
\[
u_z(\gamma)=\bigl[t(I-tP)^{-1}e^{(0)}\bigr]_z,
\qquad
s_z(\gamma)=\bigl[t(I-tP)^{-1}(e^{(0)}+e^{(a)})\bigr]_z .
\]
After each reset, the walk starts again from a site drawn according to $\pi$; conditioning on the outcome of the first cycle one obtains the ruin probability from $z$ \cite[Theorem~2.1]{PaperII} (for renewal formulas of this kind in discrete time, see \cite{ChenLiHuang2022,DasGiuggioli2022}):
\begin{equation}
Q_z(\gamma)=u_z(\gamma)+\bigl(1-s_z(\gamma)\bigr)\,C(\pi,\gamma),
\qquad
C(\pi,\gamma)=\frac{\langle\pi,u(\gamma)\rangle}{\langle\pi,s(\gamma)\rangle},
\qquad \langle\pi,x\rangle=\sum_{z\in Z}\pi_zx_z .
\label{eq:ruinC}
\end{equation}
The scalar $C(\pi,\gamma)$, the \emph{coupling constant}, is the mean $\langle\pi,Q(\gamma)\rangle$ of the ruin probability with respect to the reset distribution, and it carries all the dependence of $Q$ on $\pi$.

\paragraph{Spectral representation.} Let $d_x=(p/q)^{x/2}$ and $D=\operatorname{diag}(d_1,\dots,d_{a-1})$. The matrix $S=DPD^{-1}$ is symmetric and tridiagonal, with off-diagonal entries equal to $\sqrt{pq}$, as in the spectral theory of random walks \cite{KarlinMcGregor1959}; for the spectral structure of reset processes in general, see \cite{RoseEtAl2018}. Its eigenvalues and orthonormal eigenvectors are (see also \cite{SarvaharmanGiuggioli2020})
\[
\lambda_j=2\sqrt{pq}\,\cos\frac{j\pi}a,
\qquad
\varphi_j(x)=\sqrt{\tfrac2a}\,\sin\frac{j\pi x}a,
\qquad j,x=1,\dots,a-1 .
\]
Writing $(I-tP)^{-1}=D^{-1}(I-tS)^{-1}D$ and expanding in this basis one obtains
\begin{equation}
u_z(\gamma)=\sum_{j}h_j(\gamma)A_j(z),
\qquad
s_z(\gamma)=\sum_{j}h_j(\gamma)\bigl[A_j(z)+B_j(z)\bigr],
\qquad
h_j(\gamma)=\frac{t}{1-\lambda_jt},
\label{eq:ruinspec}
\end{equation}
with the amplitudes of the two exit channels
\[
A_j(z)=q\,\frac{d_1}{d_z}\,\varphi_j(z)\varphi_j(1),
\qquad
B_j(z)=p\,\frac{d_{a-1}}{d_z}\,\varphi_j(z)\varphi_j(a-1).
\]

\paragraph{The duality.} Let $\sigma(z)=a-z$ be the reflection of the interval. The eigenvectors have a definite parity with respect to it, $\varphi_j(a-x)=(-1)^{j+1}\varphi_j(x)$, and therefore $\varphi_j(a-1)=(-1)^{j+1}\varphi_j(1)$ and $\varphi_j(a-z)=(-1)^{j+1}\varphi_j(z)$, so that $\varphi_j(z)\varphi_j(a-1)=\varphi_j(a-z)\varphi_j(1)$: the two signs cancel. Consequently
\[
B_j(z)
=\frac{p\,d_{a-1}\,d_{a-z}}{q\,d_1\,d_z}\,A_j(a-z)
=\Bigl(\frac pq\Bigr)^{a-z}A_j(a-z).
\]
Thus,
\begin{equation}
B_j(z)=\kappa(z)\,A_j(\sigma z),
\qquad
\kappa(z)=\Bigl(\frac pq\Bigr)^{a-z},
\label{eq:ruindual}
\end{equation}
for every mode $j$ and every site $z$. The essential point is that $\kappa$ does not depend on $j$. The computation shows why: the mode enters only through the parity of $\varphi_j$, which appears twice and cancels, and the weight comes from the diagonal change of scale $D$ that makes the walk symmetric. There is also a direct reason, without spectra: the reflection $x\mapsto a-x$ sends each path that starts at $z$ and is absorbed at $a$ to a path that starts at $a-z$ and is absorbed at $0$, with the same number of steps and with the right and left steps exchanged, so that the ratio of their probabilities is $(p/q)^{a-z}$ for every path. For the reset-free walk this path relation is the symmetry of the ruin problem conditioned on its exit \cite{BeyerWaterman1977}; for diffusions, a related symmetry of the conditioned first-passage times is the first-passage duality of \cite{KrapivskyRedner2018}. The product of the weights at two symmetric sites is constant:
\[
\kappa(z)\,\kappa(\sigma z)=\Bigl(\frac pq\Bigr)^{a}=:K .
\]

\paragraph{The invariance.} Suppose that $\pi$ satisfies $\sqrt K\,\pi_{\sigma z}=\kappa(z)\,\pi_z$ for every $z$; for positive $\pi$ this means
\begin{equation}
\frac{\pi_z}{\pi_{\sigma z}}=r_z,
\qquad r_z=\Bigl(\frac{\kappa(\sigma z)}{\kappa(z)}\Bigr)^{1/2}=\Bigl(\frac pq\Bigr)^{z-a/2}.
\label{eq:ruinneutral}
\end{equation}
By \eqref{eq:ruinspec} and \eqref{eq:ruindual}, $\langle\pi,s\rangle=\langle\pi,u\rangle+\sum_z\pi_z\kappa(z)u_{\sigma z}$. Reindexing the second sum by $z\mapsto\sigma z$ and using \eqref{eq:ruinneutral}, it becomes $\sqrt K\langle\pi,u\rangle$. Therefore,
\[
C(\pi,\gamma)=\frac1{1+\sqrt K}=\frac1{1+(p/q)^{a/2}}
\qquad\text{for every }\gamma .
\]
When $a$ is even, the midpoint $a/2$ is fixed by $\sigma$, condition \eqref{eq:ruinneutral} is empty there, and $\pi=\delta_{a/2}$ gives the invariance of the ruin probability from the midpoint. Its value is the classical ruin probability from $a/2$ without resetting \cite[Chapter~XIV]{Feller},
\[
\frac{(q/p)^{a/2}-(q/p)^a}{1-(q/p)^a}=\frac1{1+(p/q)^{a/2}}
\qquad(p\ne q).
\]
For resetting to several sites, \eqref{eq:ruinneutral} describes a whole family of insensitive reset distributions, with one free mass for each pair of symmetric sites and for the midpoint.

\paragraph{What the example contains.} Each ingredient of the computation is one of the conditions of Section~\ref{sec:definitions}:
\begin{center}
\small
\begin{tabular}{@{}>{\raggedright\arraybackslash}p{0.47\textwidth}>{\raggedright\arraybackslash}p{0.45\textwidth}@{}}
\toprule
In the gambler's ruin & In the abstract structure\\
\midrule
interior sites $\{1,\dots,a-1\}$ & finite set of sites $Z$ (A1)\\
reflection $z\mapsto a-z$ & involution $\sigma$ (A2)\\
weight $(p/q)^{a-z}$, positive & positive weight $\kappa$ (A3)\\
$\kappa(z)\kappa(a-z)=(p/q)^a$ & constant product on the orbits, $K$ (A4)\\
amplitudes of the ruin channel, linearly independent & full rank (B1)\\
$B_j(z)=\kappa(z)A_j(a-z)$ for every mode & duality with a weight that does not depend on the mode (B2)\\
$t/(1-\lambda_jt)$ with distinct $\lambda_j$ & linearly independent spectral functions (H1)\\
probability of absorption before the reset & $s_z>0$ (H2)\\
\bottomrule
\end{tabular}
\end{center}
Condition (B1) holds because the matrix $(A_j(z))$ is the orthogonal matrix $(\varphi_j(z))$ multiplied on both sides by invertible diagonal matrices, since $\varphi_j(1)=\sqrt{2/a}\,\sin(j\pi/a)\neq0$. The eigenvalues $\lambda_j$ are distinct, so the functions $h_j$ are linearly independent. The formulas of this section at the level of the channels (the duality, the degree $K$, the value $1/(1+\sqrt K)$ and the classical ruin) were also checked in exact arithmetic, as identities in $t$, for $a=6,7,10,12$ and several values of $p$; the spectral representation of the two channels was checked in exact arithmetic, as an identity in $t$, for $a=6$, and in double precision for $a=7,10,12$.

\begin{remark}[The skeleton of the ruin]\label{rem:ruinskeleton}
The data $(Z,\sigma,\kappa)$ depend on the walk only through $a$ and $p/q$. The values $\log r_z=(z-a/2)\log(p/q)$ form a symmetric arithmetic progression, so that for $p\ne q$ the skeleton is isomorphic to the progression skeleton $\mathcal P_{a-1}(|\log(p/q)|)$, of degree $(p/q)^a$, of \cite[Example~2.12]{PaperVIII} (through $z\mapsto z-1$ if $p>q$ and $z\mapsto a-1-z$ if $p<q$); for $p=q$ all the weights are equal to $1$. The progression skeletons have, with respect to the Cartesian product, an arithmetic governed by mixed radix numeration \cite[Theorem~5.1]{PaperVIII}.
\end{remark}

The rest of the paper studies what follows from the conditions of the table, without reference to the walk. The invariance that we have just derived is one consequence among several; each condition does a concrete job, and the resulting structure has an algebra, a geometry and limitations of its own.

\section{Skeletons and spectral duality structures}\label{sec:definitions}

\subsection{The axioms}

In our study we consider the two families of amplitudes as data and the duality as a relation between them, as they appear in Section~\ref{sec:ruin}, where $A_j$ and $B_j$ are the amplitudes of two different exit channels. It is also the only formulation in which it makes sense to ask about the independence of the duality.

\begin{definition}[Axioms]\label{def:axioms}
Let us consider some data $(Z,\sigma,\kappa,K,\{A_j\}_{j=1}^{N},\{B_j\}_{j=1}^{N})$, where $Z$ is a set, $\sigma:Z\to Z$ is a map, $\kappa:Z\to\mathbb R$, $K\in\mathbb R$ and $A_j,B_j:Z\to\mathbb R$, and the conditions:
\begin{description}[leftmargin=3.2em,style=nextline]
\item[(A1)] $Z$ is finite.
\item[(A2)] $\sigma$ is an involution: $\sigma^2=\mathrm{id}_Z$.
\item[(A3)] $\kappa(z)>0$ for every $z\in Z$.
\item[(A4)] $\kappa(z)\,\kappa(\sigma z)=K$ for every $z\in Z$.
\item[(B1)] The vectors $\bA(z)=(A_1(z),\dots,A_N(z))\in\mathbb R^N$, $z\in Z$, are linearly independent, that is, the column vectors of the $N\times|Z|$ matrix with entries $A_j(z)$ are linearly independent.
\item[(B2)] $B_j(z)=\kappa(z)\,A_j(\sigma z)$ for every $j$ and every $z$.
\end{description}
A \emph{weighted dual skeleton} of degree $K>0$, or simply a \emph{skeleton}, is a triple $\cE=(Z,\sigma,\kappa)$ that satisfies (A1)--(A4). A \emph{complete spectral duality structure} (complete SDS) is a triple $(\cE,A,B)$ formed by a skeleton $\cE$ and amplitudes $A,B$ that satisfy (B1) and (B2).
\end{definition}

The set $Z$ may be empty. When it is not, (A3) and (A4) force $K>0$, and the degree is determined by $\kappa$; when it is, the degree is one more datum, and there is an \emph{empty skeleton} $\emptyset_K$ for each $K>0$. In \cite{PaperVI,PaperVII} this case was excluded, by asking in (A1) that $Z$ be non-empty. Admitting it changes nothing for the other skeletons and, in exchange, gives the category of Section~\ref{sec:category} its initial objects and the semiring of \cite{PaperVIII} its zero.

In a complete SDS, condition (A1) is redundant, since it follows from (B1) (Theorem~\ref{thm:independence}(b)). We keep it for coherence: a complete SDS is a skeleton with some amplitudes, and in a skeleton, which has no amplitudes, (A1) is independent of the other axioms (Theorem~\ref{thm:independence}(a)).

We write $m=|Z|=2k+f$, where $k$ is the number of non-trivial orbits of $\sigma$ and $f$ the number of fixed points, and $\nu=f+k$. We call \emph{universal invariant} of a skeleton of degree $K$ the number
\[
C^\ast=\frac1{1+\sqrt K}.
\]
We write $\Dbar=\{\pi\in[0,1]^Z:\sum_z\pi_z=1\}$ for the closed simplex of the distributions on $Z$ and $\Delta$ for its interior.

\begin{remark}[Fixed points]\label{rem:fixed}
At a fixed point $z=\sigma z$, (A4) is written $\kappa(z)^2=K$, and (A3) selects $\kappa(z)=+\sqrt K$. Positivity has moreover a second role: it is what guarantees that each orbit carries an insensitive distribution with level in $(0,1)$ (Proposition~\ref{prop:A3}).
\end{remark}

\subsection{Quotients, ratios and parametrization of the weight}

For a site $z$ of a skeleton, we call \emph{quotient} at $z$ the number
\[
r_z=\Bigl(\frac{\kappa(\sigma z)}{\kappa(z)}\Bigr)^{1/2}.
\]
We then have $r_{\sigma z}=r_z^{-1}$, and $r_z=1$ at the fixed points. We define the \emph{ratio} of a non-trivial orbit $O=\{z,\sigma z\}$ as $t_O=|\log r_z|\ge0$, which does not depend on the site of $O$ that is chosen. An orbit of ratio $0$ has equal weights at its two sites, but it is not a fixed point.

\begin{proposition}[Parametrization of the weight]\label{prop:param}
Let us fix a finite set $Z$, an involution $\sigma$, a number $K>0$ and a site $z_O$ in each non-trivial orbit $O$. Then
\[
\kappa(z_O)=\frac{\sqrt K}{r_{z_O}},\qquad\kappa(\sigma z_O)=\sqrt K\,r_{z_O},\qquad \kappa(z)=\sqrt K\ \text{ at the fixed points,}
\]
and the map $\kappa\mapsto(r_{z_O})_O$ is a bijection of the weights of degree $K$ on $(Z,\sigma)$ onto $(\mathbb R_{>0})^k$. Equivalently, the weights of degree $K$ on $(Z,\sigma)$ are the functions $\kappa=\sqrt K\,e^{-\ell}$, where $\ell:Z\to\mathbb R$ is any function with $\ell\circ\sigma=-\ell$, and then $\ell(z)=\log r_z$.
\end{proposition}

\begin{proof}
On a non-trivial orbit, the two equations $\kappa(z_O)\kappa(\sigma z_O)=K$ and $\kappa(\sigma z_O)/\kappa(z_O)=r_{z_O}^2$ have the unique positive solution indicated. At a fixed point Remark~\ref{rem:fixed} applies. Conversely, these formulas define a weight of degree $K$ with the prescribed quotients.
\end{proof}

The proposition separates the global invariant $K$, which grades the class of skeletons (Section~\ref{sec:category}), from the internal coordinates $r_{z_O}$, one per orbit. In the model of the gambler's ruin, $r_z=(p/q)^{z-a/2}$.

\begin{proposition}[Every skeleton is complete]\label{prop:complete}
Every skeleton admits amplitudes that satisfy \textup{(B1)} and \textup{(B2)}.
\end{proposition}

\begin{proof}
We number $Z=\{z_1,\dots,z_m\}$, we put $N=m$ and $A_j(z_i)=\delta_{ij}$, and we define $B$ by (B2). For $Z=\emptyset$ we take $N=0$.
\end{proof}

Thus, (B1) and (B2) do not restrict which skeletons appear: every skeleton is that of some complete SDS, which we shall call simply SDS when there is no confusion. The amplitudes are the bridge between the skeleton and its concrete spectral realizations; the category of Section~\ref{sec:category}, on the contrary, sees only the skeleton.

\subsection{Spectral realizations}\label{subsec:analytic}

\begin{definition}[Spectral realization]\label{def:realization}
Let $\cE$ be a skeleton, $A,B$ amplitudes that satisfy (B2), and $h=(h_1,\dots,h_N)$, with $h_j:(0,1)\to\mathbb R$, functions, the \emph{spectral functions}. We define
\begin{equation}
u_z(\gamma)=\sum_{j}h_j(\gamma)A_j(z),
\qquad
s_z(\gamma)=\sum_{j}h_j(\gamma)\bigl[A_j(z)+B_j(z)\bigr],
\label{eq:us}
\end{equation}
so that $s_z=u_z+\kappa(z)\,u_{\sigma z}$ by (B2). We consider the hypotheses:
\begin{description}[leftmargin=3.2em,style=nextline]
\item[(H1)] $h_1,\dots,h_N$ are linearly independent as functions on $(0,1)$.
\item[(H2)] $s_z(\gamma)>0$ for every $z$ and every $\gamma$.
\end{description}
A \emph{spectral realization} is a quadruple $(\cE,A,B,h)$ where $(\cE,A,B)$ is a complete SDS and the spectral functions $h$ satisfy (H1) and (H2).
\end{definition}

In the gambler's ruin, $h_j(\gamma)=t/(1-\lambda_jt)$, where $\lambda_j=2\sqrt{pq}\cos(j\pi/a)$ are the eigenvalues of the transition matrix $P$ (Section~\ref{sec:ruin}), and in the realizations studied in \cite{PaperIII,PaperIV} the spectral functions have this same form, with $\lambda_j$ the eigenvalues of the corresponding transition matrix, up to a common non-vanishing factor, a function of $\gamma$ that multiplies all of them; (H1) holds when these eigenvalues are distinct. We write $g_\lambda(\gamma)=t/(1-\lambda t)$ and say that the spectral functions are \emph{of resolvent type} when $h_j=g_{\lambda_j}$ for every $j$. In what follows it is not used that $\gamma$ is a resetting probability: it is an abstract spectral parameter. Conditions (H1) and (H2) are hypotheses of theorems, not axioms of the structure, and they are kept apart because they behave differently from the axioms under the operations of Section~\ref{sec:category}.

For $\pi\in\Dbar$, we define the \emph{coupling functional} as
\[
C(\pi,\gamma)=\frac{\langle\pi,u(\gamma)\rangle}{\langle\pi,s(\gamma)\rangle},
\]
which in the example is the coupling constant \eqref{eq:ruinC}. Under (H2) it is defined on the whole of $\Dbar$.

\begin{definition}[Insensitive and neutral distributions]\label{def:insensitive}
We say that a distribution $\pi\in\Dbar$ is \emph{insensitive at level $c\in\mathbb R$} if $\langle\pi,u(\gamma)-c\,s(\gamma)\rangle=0$ for every $\gamma\in(0,1)$; when $\langle\pi,s(\gamma)\rangle\ne0$, for instance under (H2), this means that $C(\pi,\gamma)=c$ for every $\gamma$. For a skeleton, we define the \emph{separatrix} as
\[
\Sbar=\bigl\{\pi\in\Dbar:\ \sqrt K\,\pi_{\sigma z}=\kappa(z)\,\pi_z\ \text{ for every }z\in Z\bigr\},
\]
and its elements are called \emph{neutral}. On the open simplex the condition is written $\pi_z/\pi_{\sigma z}=r_z$, and it is empty at the fixed points. We denote $\Sigma=\Sbar\cap\Delta$.
\end{definition}

For each orbit $O$, let $e_O$ be the neutral distribution supported on $O$: $e_O=\delta_z$ if $O=\{z\}$ is a fixed point, and $e_O=(r_z^{1/2}\delta_z+r_z^{-1/2}\delta_{\sigma z})/(r_z^{1/2}+r_z^{-1/2})$ if $O=\{z,\sigma z\}$ is free. The condition that defines $\Sbar$ relates only the two sites of each orbit, so $\Sbar$ is the simplex with vertices the $\nu$ distributions $e_O$, of dimension $\nu-1=f+k-1$, and $\Sigma$ is its relative interior \cite[Section~6]{PaperVIII}.

\begin{lemma}[$C^\ast$ is the value at neutrality]\label{lem:Cstar}
Let $(\cE,A,B,h)$ be formed by a skeleton $\cE$, amplitudes $A,B$ that satisfy \textup{(B2)} and arbitrary spectral functions $h$. For every $\pi\in\Sbar$ and every $\gamma$, $\langle\pi,s(\gamma)\rangle=(1+\sqrt K)\langle\pi,u(\gamma)\rangle$, so that $\pi$ is insensitive at level $C^\ast$.
\end{lemma}

\begin{proof}
By (B2), $\langle\pi,s\rangle=\langle\pi,u\rangle+\sum_z\pi_z\kappa(z)u_{\sigma z}$. Reindexing by $z\mapsto\sigma z$, the second sum is $\sum_z\pi_{\sigma z}\kappa(\sigma z)u_z$, and the neutrality condition at $\sigma z$ gives $\pi_{\sigma z}\kappa(\sigma z)=\sqrt K\,\pi_z$. Therefore $\langle\pi,u-C^\ast s\rangle=\langle\pi,u\rangle(1-C^\ast(1+\sqrt K))=0$.
\end{proof}

This lemma reconciles two readings of $C^\ast$: defined as a function of the degree, it is the value of the coupling functional at every neutral distribution, for every $\gamma$ and every choice of amplitudes. The converse, that the neutral distributions are the only insensitive ones, is Theorem~\ref{thm:characterisation}.

\section{Insensitive distributions}\label{sec:insensitive}

In this section we work in a wider framework than that of the axioms: in order to be able to study them one at a time in Section~\ref{sec:axioms}, we prove the results of this section for an arbitrary bijection $\sigma$ of a finite set and an arbitrary real weight that does not vanish. For a bijection $\sigma$ of a finite set, $\nu(\sigma)$ denotes the number of its cycles, fixed points included, so that $\nu(\sigma)=\nu$ for an involution, and $e(\sigma)$ the number of its cycles of even length. For a cycle $O$, of length $|O|$, and a weight $\kappa:Z\to\mathbb R\setminus\{0\}$, we denote by $\kb_O$ the geometric mean of $|\kappa|$ on $O$:
\[
\kb_O=\Bigl(\prod_{z\in O}|\kappa(z)|\Bigr)^{1/|O|}.
\]
If $\sigma$ is an involution and $\kappa>0$, then $\kb_O=\sqrt{\kappa(z)\kappa(\sigma z)}$ on a non-trivial orbit and $\kb_O=\kappa(z)$ at a fixed point; under (A2)--(A4), $\kb_O=\sqrt K$ for every orbit.

\subsection{A reduction lemma}

Let $T:\mathbb R^Z\to\mathbb R^N$, $Tx=\sum_zx_z\bA(z)$, be the amplitude map; condition (B1) says exactly that $T$ is injective. For $c\in\mathbb R$, let $L_c:\mathbb R^Z\to\mathbb R^Z$ be the linear map
\begin{equation}
(L_cx)_{\sigma z}=(1-c)\,x_{\sigma z}-c\,\kappa(z)\,x_z,\qquad z\in Z,
\label{eq:Lc}
\end{equation}
which is well defined because $\sigma$ is a bijection. It can also be written $(L_cx)_z=(1-c)x_z-c\,\kappa(\sigma^{-1}z)\,x_{\sigma^{-1}z}$, but we use the form \eqref{eq:Lc} because with it the balance relations that follow are read along the cycle.

\begin{lemma}[Reduction]\label{lem:reduction}
Let $Z$ be finite, $\sigma$ a bijection of $Z$ and $\kappa:Z\to\mathbb R$, and suppose that \textup{(B2)} and \textup{(H1)} hold. Then $\pi\in\Dbar$ is insensitive at level $c$ if and only if $TL_c\pi=0$.
\end{lemma}

\begin{proof}
By \eqref{eq:us} and (B2), $\langle\pi,u(\gamma)-c\,s(\gamma)\rangle=\sum_j h_j(\gamma)\sum_z\pi_z\bigl[(1-c)A_j(z)-c\,\kappa(z)A_j(\sigma z)\bigr]$. By (H1), this vanishes for every $\gamma$ if and only if the coefficient of each $h_j$ vanishes, that is, if and only if $\sum_z\pi_z[(1-c)\bA(z)-c\,\kappa(z)\bA(\sigma z)]=0$. Since $\sigma$ is a bijection, we can group the coefficient of $\bA(w)$ for $w=\sigma z$, and the left-hand side becomes $\sum_z\bigl[(1-c)\pi_{\sigma z}-c\,\kappa(z)\pi_z\bigr]\bA(\sigma z)=TL_c\pi$.
\end{proof}

The lemma is the abstract form of a mode-by-mode reduction: it turns a functional identity in $\gamma$ into a linear problem of finite dimension. For this it is enough to have a spectral representation \eqref{eq:us}, the independence (H1) and a duality (B2) with a weight that does not depend on the mode, and it is this last point that allows a single distribution to balance all the modes at once. The probabilistic structure does not intervene at any moment.

\subsection{The structure theorem}

\begin{theorem}[Structure of the insensitive distributions]\label{thm:master}
Let $Z$ be finite, $\sigma$ a bijection of $Z$ and $\kappa:Z\to\mathbb R\setminus\{0\}$, and suppose that \textup{(B1)}, \textup{(B2)} and \textup{(H1)} hold. No distribution is insensitive at level $0$ or $1$, and, for $\pi\in\Dbar$ and $c\notin\{0,1\}$, $\pi$ is insensitive at level $c$ if and only if the following conditions hold:
\begin{enumerate}[label=\textup{(\roman*)}]
\item every cycle $O$ of $\sigma$ that meets $\supp\pi$ is contained in $\supp\pi$, $\kappa$ has a constant sign $\varepsilon_O$ on $O$, and $(1-c)/c=\varepsilon_O\,\kb_O$;
\item on each of these cycles, $\varepsilon_O\kb_O\,\pi_{\sigma z}=\kappa(z)\,\pi_z$ for every $z\in O$.
\end{enumerate}
In particular, every insensitive level is of the form $c=1/(1+\varepsilon_O\kb_O)$, where $O$ is a cycle on which $\kappa$ has constant sign $\varepsilon_O$ and $\varepsilon_O\kb_O\ne-1$; on the contrary, a cycle with $\varepsilon_O\kb_O=-1$ carries no insensitive distribution. Finally, the set of the distributions insensitive at a level $c\ne0,1$ is empty or is a simplex of dimension $n_c-1$, where $n_c$ is the number of cycles $O$ of constant sign $\varepsilon_O$ with $\varepsilon_O\kb_O=(1-c)/c$.
\end{theorem}

\begin{proof}
By (B1), $T$ is injective, so, by Lemma~\ref{lem:reduction}, $\pi$ is insensitive at level $c$ if and only if $L_c\pi=0$, that is,
\begin{equation}
(1-c)\,\pi_{\sigma z}=c\,\kappa(z)\,\pi_z\qquad\text{for every }z\in Z.
\label{eq:balance}
\end{equation}
Suppose that \eqref{eq:balance} holds, and let $\pi_z>0$ for some $z$ of a cycle $O$. If $c=1$, \eqref{eq:balance} at $z$ gives $\kappa(z)\pi_z=0$, which is impossible. If $c=0$, it gives $\pi_{\sigma w}=0$ for every $w$, hence $\pi=0$, which is also impossible. So $c\notin\{0,1\}$, and \eqref{eq:balance} is written $\pi_{\sigma z}=\frac{c}{1-c}\,\kappa(z)\,\pi_z$. The left-hand side is non-negative and the right-hand side is not zero, so $\frac{c}{1-c}\kappa(z)>0$ and $\pi_{\sigma z}>0$. Iterating along the cycle, $\pi$ is positive on the whole of $O$ and $\operatorname{sgn}\kappa(w)=\operatorname{sgn}\frac{c}{1-c}$ for every $w\in O$; we call this sign $\varepsilon_O$. Going once around the cycle gives
\[
\pi_z=\Bigl(\frac{c}{1-c}\Bigr)^{|O|}\prod_{w\in O}\kappa(w)\;\pi_z,
\qquad\text{hence}\qquad
\Bigl|\frac{1-c}{c}\Bigr|^{|O|}=\kb_O^{\,|O|}.
\]
Since $(1-c)/c$ has sign $\varepsilon_O$, this gives $(1-c)/c=\varepsilon_O\kb_O$, which is (i), and substituting into \eqref{eq:balance} one obtains (ii).

Conversely, suppose (i) and (ii). If $z$ is in a cycle contained in $\supp\pi$, then $1-c=c\,\varepsilon_O\kb_O$, and \eqref{eq:balance} is (ii) multiplied by $c$. If $z$ is in a cycle disjoint from $\supp\pi$, both sides of \eqref{eq:balance} vanish. Therefore $L_c\pi=0$.

For the last statement, on a cycle of constant sign with $\varepsilon_O\kb_O=(1-c)/c$, relation (ii) determines $\pi|_O$ up to a positive factor; the consistency condition when going around the cycle is $\prod_O\kappa=(\varepsilon_O\kb_O)^{|O|}$, which holds by the definition of $\kb_O$ and the constancy of the sign. Thus, the distributions insensitive at level $c$ are the convex combinations of the $n_c$ normalized cycle vectors.
\end{proof}

For $\kappa>0$, condition (ii) says that $\pi|_O$ is a positive eigenvector of the weighted cyclic permutation $x\mapsto(\kappa(\sigma^{-1}z)x_{\sigma^{-1}z})_z$ on $O$, so that this part of the theorem is a case of the Perron--Frobenius theory of non-negative matrices \cite[Chapter~2]{BermanPlemmons}; the theorem adds the reduction to this problem, the signed case and the description of all the levels.

\begin{remark}[The level of a cycle]\label{rem:level}
For $\kappa>0$, the theorem assigns to each cycle $O$ an intrinsic number, its \emph{level} $c_O=1/(1+\kb_O)\in(0,1)$. Insensitivity is a local phenomenon: a distribution is insensitive exactly when all the cycles that it charges have the same level and are internally balanced. In this sense, the universal invariant $C^\ast=1/(1+\sqrt K)$ is the common level of all the orbits of a skeleton.
\end{remark}

\begin{theorem}[Characterization of neutrality]\label{thm:characterisation}
Let $(\cE,A,B,h)$ be a spectral realization. A distribution $\pi\in\Dbar$ is insensitive at some level if and only if $\pi\in\Sbar$, and the level is then $C^\ast$. In particular, the insensitive distributions form the simplex $\Sbar$, of dimension $f+k-1$, which meets the open simplex when $Z\neq\emptyset$.
\end{theorem}

\begin{proof}
By (A2)--(A4), every orbit has $\kappa>0$ and $\kb_O=\sqrt K$. By Theorem~\ref{thm:master}, the only possible level is the $c$ with $(1-c)/c=\sqrt K$, that is, $C^\ast$, condition (ii) is the condition that defines $\Sbar$, and $n_{C^\ast}=f+k$.
\end{proof}

In the model of the gambler's ruin, the theorem says that the only reset distributions for which the ruin probability, starting from the reset distribution itself, does not depend on the resetting rate are those of \eqref{eq:ruinneutral}.

\section{The response rank}\label{sec:rank}

In this section, $(\cE,A,B,h)$ is formed by a non-empty skeleton $\cE$, amplitudes $A,B$ that satisfy (B2) and spectral functions $h$ that satisfy (H2); conditions (B1) and (H1) are not assumed unless it is said.

We are now interested in how the coupling functional responds to the spectral parameter when the reset distribution moves slightly away from the separatrix. For this we fix a neutral distribution $\pi^\ast\in\Sigma$ and compute the differential of $C(\cdot,\gamma)$ at $\pi^\ast$: on the tangent vectors $x$ with $\sum_zx_z=0$, it is $x\mapsto\langle x,\psi(\gamma)\rangle$, with
\begin{equation}
\psi(\gamma)=\frac{u(\gamma)-C^\ast s(\gamma)}{\langle\pi^\ast,s(\gamma)\rangle},
\label{eq:psi}
\end{equation}
where Lemma~\ref{lem:Cstar} has been used to replace $\langle\pi^\ast,u\rangle/\langle\pi^\ast,s\rangle$ by $C^\ast$. We define the \emph{response rank} as
\[
\rresp=\dim\spn\{\psi(\gamma):\gamma\in(0,1)\},
\]
that is, the number of independent directions in which the coupling functional detects a deformation of the reset distribution. The span is computed in $\mathbb R^Z$. It could be objected that two vectors that differ by a multiple of $\mathbf 1=(1,\dots,1)$ define the same functional on the tangent space, and that one should work in the quotient $\mathbb R^Z/\mathbb R\mathbf 1$. This is not necessary: by Lemma~\ref{lem:antisymmetry}, every $\psi(\gamma)$ lies in the subspace $W=\{v:v_{\sigma z}=-r_zv_z\}$, and $W\cap\mathbb R\mathbf 1=0$ because $r_z>0$, so the dimension is the same in $\mathbb R^Z$ as in the quotient.

\begin{lemma}[Twisted antisymmetry]\label{lem:antisymmetry}
Let $v_z(\gamma)=\sqrt K\,u_z(\gamma)-\kappa(z)\,u_{\sigma z}(\gamma)$. Then
\[
\psi(\gamma)=\frac{v(\gamma)}{(1+\sqrt K)\,\langle\pi^\ast,s(\gamma)\rangle},
\qquad
v_{\sigma z}=-\,r_z\,v_z\quad\text{for every }z\in Z;
\]
in particular, $v_z=0$ at every fixed point.
\end{lemma}

\begin{proof}
From $s_z=u_z+\kappa(z)u_{\sigma z}$ and $C^\ast=(1+\sqrt K)^{-1}$ we obtain
\[
u_z-C^\ast s_z=(1-C^\ast)u_z-C^\ast\kappa(z)u_{\sigma z}=\frac{\sqrt K\,u_z-\kappa(z)u_{\sigma z}}{1+\sqrt K}=\frac{v_z}{1+\sqrt K}.
\]
Using $\kappa(z)\kappa(\sigma z)=K$, one obtains
\[
\kappa(z)\,v_{\sigma z}=\sqrt K\,\kappa(z)u_{\sigma z}-K\,u_z=-\sqrt K\,v_z,
\]
whence $v_{\sigma z}=-r_zv_z$, since $\sqrt K/\kappa(z)=r_z$ by Proposition~\ref{prop:param}. Finally, at a fixed point $\sigma z=z$ and $r_z=1$, so this relation reduces to $v_z=-v_z$, that is, $v_z=0$.
\end{proof}

The response is, therefore, odd with respect to the involution, twisted by the weight, and it is determined by one number on each free orbit. In the model of the gambler's ruin, this is the change of sign of the response across the midpoint. Let us fix a site $z_i$ in each free orbit, $i=1,\dots,k$, and define the $N\times k$ matrix
\[
M_{ji}=\sqrt K\,A_j(z_i)-\kappa(z_i)\,A_j(\sigma z_i),
\]
whose columns are $c_i=\sqrt K\,\bA(z_i)-\kappa(z_i)\bA(\sigma z_i)$.

\begin{theorem}[The response rank is the rank of $M$]\label{thm:rankM}
Let $(\cE,A,B,h)$ be formed by a non-empty skeleton $\cE$, amplitudes $A,B$ that satisfy \textup{(B2)} and spectral functions $h$ that satisfy \textup{(H1)} and \textup{(H2)}. Then $\rresp=\rank M$. In particular, $\rresp\le k$, with equality if the $2k$ vectors $\bA(z)$, for $z$ in free orbits, are linearly independent; this holds in every spectral realization.
\end{theorem}

\begin{proof}
By Lemma~\ref{lem:antisymmetry}, $\psi(\gamma)$ is a positive multiple of $v(\gamma)$, and $v(\gamma)$ is determined by its values $v_{z_1},\dots,v_{z_k}$. By \eqref{eq:us},
\[
\bigl(v_{z_1}(\gamma),\dots,v_{z_k}(\gamma)\bigr)=M^{\mathsf T}h(\gamma),\qquad h=(h_1,\dots,h_N).
\]
By (H1), the vectors $h(\gamma)$, $\gamma\in(0,1)$, span $\mathbb R^N$: otherwise, some $\alpha\ne0$ would satisfy $\alpha\cdot h(\gamma)=0$ for every $\gamma$, that is, $\sum_j\alpha_jh_j\equiv0$. Therefore, the subspace spanned by the responses is $\operatorname{im}M^{\mathsf T}$, of dimension $\rank M$. If the $2k$ vectors $\bA(z_i)$, $\bA(\sigma z_i)$ are linearly independent, a relation $\sum_i\lambda_ic_i=0$ gives $\lambda_i\sqrt K=0$ for every $i$, so $\rank M=k$.
\end{proof}

It is worth pausing on what the theorem says. It does not compute the response rank in a favourable case, but identifies it in general. The bound $\rresp\le k$ holds without any condition on the amplitudes, and the equality depends on $M$, not on the amplitudes being independent: even if these degenerate, the response rank is still well defined and is given by the same formula, in which the amplitudes of the fixed points do not intervene. For a spectral realization one obtains $\rresp=k$, so that an analytic quantity, the dimension of the response, coincides with an integer that is read on the involution.

Hypothesis (H1), on the other hand, cannot be removed. If the spectral functions are dependent, the vectors $h(\gamma)$ span a proper subspace of $\mathbb R^N$ and $\rresp$ can be smaller than $\rank M$; Example~\ref{ex:9-12} shows that this happens in products. Even so, the response rank is still determined, now by the dimension of the subspace spanned by the spectral functions:

\begin{proposition}[Without (H1)]\label{prop:withoutH1}
Let $(\cE,A,B,h)$ be formed by a non-empty skeleton $\cE$, amplitudes $A,B$ that satisfy \textup{(B2)} and spectral functions $h$ that satisfy \textup{(H2)}, and let $d$ be the dimension of the subspace spanned by $h_1,\dots,h_N$ in the space of real functions on $(0,1)$. Then the vectors $h(\gamma)$, $\gamma\in(0,1)$, span a subspace $\mathcal H\subset\mathbb R^N$ of dimension $d$, and
\[
\rresp=\dim M^{\mathsf T}(\mathcal H)\le\min(\rank M,\,d).
\]
\end{proposition}

\begin{proof}
Let $L$ be the map that sends a linear form $\varphi$ on $\mathbb R^N$ to the function $\gamma\mapsto\varphi(h(\gamma))$. Its kernel is the annihilator of $\mathcal H$, of dimension $N-\dim\mathcal H$. Since $\varphi(h(\gamma))=\sum_j\varphi(e_j)h_j(\gamma)$, its image is the subspace spanned by $h_1,\dots,h_N$, of dimension $d$. By the rank theorem, $N=d+N-\dim\mathcal H$, so $\dim\mathcal H=d$, and, as in the proof of Theorem~\ref{thm:rankM}, the subspace spanned by the responses is $M^{\mathsf T}(\mathcal H)$.
\end{proof}

Under (H1), $d=N$ and $\mathcal H=\mathbb R^N$, and the proposition reduces to Theorem~\ref{thm:rankM}.

The matrix $M$ has moreover a second meaning, now for insensitivity: it decides whether the separatrix exhausts the distributions insensitive at level $C^\ast$.

\begin{theorem}[The $C^\ast$-level set]\label{thm:levelset}
Under the hypotheses of Theorem~\ref{thm:rankM}, the set of the distributions insensitive at level $C^\ast$ contains $\Sbar$, and it is equal to $\Sbar$ if and only if $\rank M=k$. Consequently,
\[
\rresp=k
\quad\Longleftrightarrow\quad
\rank M=k
\quad\Longleftrightarrow\quad
\{\pi\in\Dbar:\ C(\pi,\cdot)\equiv C^\ast\}=\Sbar .
\]
\end{theorem}

\begin{proof}
For $\pi\in\Dbar$, let $\eta_i(\pi)=\sqrt K\,\pi_{z_i}-\kappa(\sigma z_i)\,\pi_{\sigma z_i}$. Then $\pi\in\Sbar$ if and only if $\eta(\pi)=0$: the condition of Definition~\ref{def:insensitive} at $z=\sigma z_i$ is $\eta_i=0$, at $z=z_i$ it is equivalent to it by (A4), and at the fixed points it is automatic. We compute $L_{C^\ast}\pi$ from \eqref{eq:Lc}. At a fixed point it vanishes, since $1-C^\ast=C^\ast\sqrt K$. On a free orbit, $(L_{C^\ast}\pi)_{z_i}=C^\ast\eta_i$ and, using $\kappa(z_i)=K/\kappa(\sigma z_i)$ and $\kappa(\sigma z_i)=\sqrt K\,r_{z_i}$,
\[
(L_{C^\ast}\pi)_{\sigma z_i}=C^\ast\bigl[\sqrt K\,\pi_{\sigma z_i}-\kappa(z_i)\pi_{z_i}\bigr]=-\frac{C^\ast}{r_{z_i}}\,\eta_i .
\]
Therefore
\[
TL_{C^\ast}\pi=C^\ast\sum_i\eta_i\Bigl[\bA(z_i)-\tfrac1{r_{z_i}}\bA(\sigma z_i)\Bigr]=\frac{C^\ast}{\sqrt K}\sum_i\eta_i\,c_i=\frac{C^\ast}{\sqrt K}\,M\eta(\pi),
\]
because $\kappa(z_i)/\sqrt K=1/r_{z_i}$. By Lemma~\ref{lem:reduction}, $\pi$ is insensitive at level $C^\ast$ if and only if $M\eta(\pi)=0$. If $\rank M=k$, this forces $\eta(\pi)=0$, that is, $\pi\in\Sbar$. If $\rank M<k$, let us take $0\ne\eta\in\ker M$ and an interior neutral distribution $\pi^0$, for instance $\pi^0=\nu^{-1}\sum_Oe_O$, and let $x\in\mathbb R^Z$ with $x_{z_i}=\eta_i/\sqrt K$ and zeros elsewhere, so that $\eta(\pi^0+\varepsilon x)=\varepsilon\eta$. For small $\varepsilon>0$, $\pi^0+\varepsilon x$ is positive, and its normalization is insensitive at level $C^\ast$ but not neutral. The first equivalence of the formula is Theorem~\ref{thm:rankM}.
\end{proof}

\begin{example}[Maximal response rank without full rank]\label{ex:B1}
Let us take a free orbit $\{z_1,z_2\}$ with $r_{z_1}\ne1$, without fixed points, positive amplitudes with $\bA(z_1)=\bA(z_2)$, $B$ given by (B2), and positive spectral functions that satisfy (H1), for instance of resolvent type, so that (H2) holds. Then (B1) fails, but $c_1=(\sqrt K-\kappa(z_1))\bA(z_1)\ne0$, so $\rank M=k=1$. By Theorems~\ref{thm:rankM} and~\ref{thm:levelset}, $\rresp=1$ and the $C^\ast$-level set is exactly $\Sbar$. However, $u_{z_1}=u_{z_2}$, so
\[
C(\pi,\gamma)=\frac{1}{1+\pi_{z_1}\kappa(z_1)+\pi_{z_2}\kappa(z_2)}
\]
does not depend on $\gamma$ for \emph{any} $\pi$. Thus, every distribution is insensitive, but at a level that depends on $\pi$ and that is equal to $C^\ast$ only on $\Sbar$. This does not contradict Theorem~\ref{thm:master}, which assumes (B1): without this condition there can be insensitive distributions at any level, and Theorem~\ref{thm:levelset} only controls those at level $C^\ast$.
\end{example}

\section{The axioms}\label{sec:axioms}

Until now we have always used the axioms together; in this section we separate them, first to see that they are independent, that is, that none of them follows from the others, and then to study, one by one, what each of them contributes to the phenomenon of insensitivity. The tool will be the structure theorem of Section~\ref{sec:insensitive}, which was proved precisely for an arbitrary bijection and weight.

\subsection{Independence}

\begin{theorem}[Independence]\label{thm:independence}
\leavevmode
\begin{enumerate}[label=\textup{(\alph*)}]
\item The skeleton conditions \textup{(A1)}, \textup{(A2)}, \textup{(A3)}, \textup{(A4)} are independent: none of them follows from the other three.
\item Condition \textup{(B1)} implies \textup{(A1)}.
\item Conditions \textup{(A2)}, \textup{(A3)}, \textup{(A4)}, \textup{(B1)}, \textup{(B2)} are independent: none of them follows from the other four.
\end{enumerate}
Consequently, a complete SDS can be defined by the five independent conditions \textup{(A2)}--\textup{(A4)}, \textup{(B1)}, \textup{(B2)}, the finiteness of $Z$ being a consequence.
\end{theorem}

\begin{proof}
(b) If the vectors $\bA(z)$, $z\in Z$, are linearly independent in $\mathbb R^N$, every finite subset of $Z$ has at most $N$ elements, so $|Z|\le N$.

(a) and (c) follow from the countermodels that come next, each of which satisfies all the conditions in question except the indicated one. In the countermodels of (A2)--(A4) we take $A=I_m$, which satisfies (B1), and $B$ defined by (B2), so that they serve for (a) and for (c) at the same time.
\end{proof}

\begin{countermodel}[(A1), for skeletons]\label{cm:A1}
$Z=\mathbb Z$, $\sigma(z)=-z$, $\kappa\equiv1$, $K=1$. Conditions (A2)--(A4) hold and $Z$ is infinite. By part (b), there is no such countermodel for complete structures.
\end{countermodel}

\begin{countermodel}[(A2)]\label{cm:A2}
$Z=\{0,1,2\}$, $\sigma=(0\,1\,2)$, $\kappa\equiv1$, $K=1$. Then $\kappa>0$ and $\kappa(z)\kappa(\sigma z)=1$ for every $z$, but $\sigma^2(0)=2\ne0$.
\end{countermodel}

\begin{countermodel}[(A3)]\label{cm:A3}
$Z=\{0,1\}$, $\sigma=(0\,1)$, $\kappa=(-2,-3)$, $K=6$. Then $\sigma^2=\mathrm{id}$ and $\kappa(0)\kappa(1)=6$, but $\kappa<0$.
\end{countermodel}

\begin{countermodel}[(A4)]\label{cm:A4}
$Z=\{0,1,2,3\}$, $\sigma=(0\,1)(2\,3)$, $\kappa=(2,3,1,1)$. Then $\sigma^2=\mathrm{id}$ and $\kappa>0$, but the products on the orbits are $6$ and $1$.
\end{countermodel}

\begin{countermodel}[(B1)]\label{cm:B1}
Any skeleton with $m\ge2$, amplitudes with $\bA(z_1)=\bA(z_2)$ for two distinct sites, and $B$ defined by (B2).
\end{countermodel}

\begin{countermodel}[(B2)]\label{cm:B2}
Any skeleton with $m\ge2$, $A=I_m$, and $B$ the matrix with all entries equal to $1$. Then no vector $\bB(z)$ is proportional to a vector $\bA(w)$, while under (B2) every $\bB(z)$ is proportional to $\bA(\sigma z)$.
\end{countermodel}

\begin{remark}[Independent is not the same as idle]\label{rem:notidle}
The countermodels show that no axiom can be \emph{deduced} from the others, but they do not say \emph{what each one is used for}: these are two different questions, with different answers, as two examples show. In Countermodel~\ref{cm:A2}, (A2) fails, because the permutation is not an involution, and nevertheless, with $A=I_3$ and $B$ defined by (B2), the uniform distribution is insensitive at level $\tfrac12$ (Theorem~\ref{thm:master}); the invariance survives, therefore, without (A2), and what (A2) then does is another question, which is answered in Section~\ref{subsec:A2}. In Countermodel~\ref{cm:B2}, on the other hand, (B2) fails, and what is lost is the insensitivity of the neutral distributions. Other distributions can still be insensitive, by a different mechanism: with $A=I_m$ and $B$ the matrix of ones, the uniform distribution, which in general is not neutral, is insensitive at level $1/(m+1)$ for any spectral functions, as in Proposition~\ref{prop:cheap}. To see the loss in a concrete case, let us take a free orbit $\{z_1,z_2\}$ and a fixed point $z_3$, with $\kappa(z_1)=1$, $\kappa(z_2)=4$ and $\kappa(z_3)=2$, so that $K=4$ and $C^\ast=\tfrac13$; let us take $A=I_3$, spectral functions $h_j(\gamma)=t/(1-\lambda_jt)$ with $\lambda=(\tfrac12,-\tfrac14,\tfrac14)$, and the neutral distribution $\pi^\ast=(\tfrac12,\tfrac14,\tfrac14)$, in the same order $z_1,z_2,z_3$. With $B$ given by (B2), $C(\pi^\ast,\gamma)=\tfrac13=C^\ast$ at $\gamma=\tfrac15,\tfrac12,\tfrac45$, while with $B$ the matrix of ones, as in the countermodel, the three values are $\tfrac{13}{49}$, $\tfrac{37}{143}$ and $\tfrac{253}{999}$: they are not constant, and none of them is $C^\ast$. Without (B2), the same distribution stops being insensitive.
\end{remark}

In the rest of the section we determine what each axiom does. The tool is Theorem~\ref{thm:master}, which holds without (A2), without (A3) and without (A4).

\subsection{The constant product on the orbits (A4)}\label{subsec:A4}

We begin with the condition on the product on the orbits. According to the structure theorem, on each cycle the level of an insensitive distribution is fixed by the geometric mean $\kb_O$, and the question is then what is needed for an insensitive distribution to charge all the cycles at once.

\begin{corollary}[(A4) and full support]\label{cor:A4}
Let $Z$ be finite and non-empty, $\sigma$ a bijection of $Z$ and $\kappa>0$, and assume \textup{(B1)}, \textup{(B2)} and \textup{(H1)}. Then there exists an insensitive distribution in the open simplex if and only if all the cycles of $\sigma$ have the same geometric mean $\kb_O$. If moreover $\sigma$ is an involution, this happens if and only if \textup{(A4)} holds, and the level is then $C^\ast$.
\end{corollary}

\begin{proof}
An interior distribution is positive at all the sites, so it charges all the cycles, that is, it gives them positive mass; by Theorem~\ref{thm:master}, all the $\kb_O$ coincide. Conversely, if all of them are equal to $g$, the distribution that is balanced on each cycle, with arbitrary positive masses, is insensitive at level $1/(1+g)$. If $\sigma$ is an involution, then $\kb_O^2=\kappa(z)\kappa(\sigma z)$ on a free orbit and $\kb_O^2=\kappa(z)^2=\kappa(z)\kappa(\sigma z)$ at a fixed point, and therefore all the $\kb_O$ are equal if and only if $\kappa(z)\kappa(\sigma z)$ is constant, which is (A4) with $K=g^2$.
\end{proof}

\begin{remark}[The axiom lives between orbits]\label{rem:pair}
A single free orbit $\{z,z'\}$ with arbitrary positive weights always carries an insensitive distribution: by Theorem~\ref{thm:master}, the distribution with $\pi_z/\pi_{z'}=(\kappa(z')/\kappa(z))^{1/2}$ is insensitive at level $1/(1+\sqrt{\kappa(z)\kappa(z')})$; no condition on the product intervenes. Condition (A4) is not, therefore, a condition on each orbit: it is the condition that all the orbits share a level, and it is what turns the separate equilibria of the orbits into a single separatrix that meets the interior. Without (A4), the insensitive distributions form simplices in proper faces of $\Dbar$, pairwise disjoint, one for each value of the product on the orbits, and none of them meets the interior. In Countermodel~\ref{cm:A4}, each of these simplices reduces to a point: the balanced distribution on the first orbit, at level $1/(1+\sqrt6)$, and the balanced distribution on the second, at level $\tfrac12$.
\end{remark}

For a bijection that is not an involution, the condition that all the $\kb_O$ are equal is strictly weaker than the pointwise condition $\kappa(z)\kappa(\sigma z)=K$. For example, the $3$-cycle $z_0\mapsto z_1\mapsto z_2\mapsto z_0$ with $\kappa(z_0)=1$, $\kappa(z_1)=2$ and $\kappa(z_2)=\tfrac12$ has $\kb_O=1$, so the balanced distribution $\pi\propto(1,1,2)$, in the same order, is insensitive at level $\tfrac12$, while the products $\kappa(z_i)\kappa(\sigma z_i)$ are $2$, $1$ and $\tfrac12$. The pointwise form of (A4), that is, the condition $\kappa(z)\kappa(\sigma z)=K$ for each $z$, and not only the equality of the means $\kb_O$, is the natural one because $\sigma$ is an involution; Section~\ref{subsec:A2} shows that, for other permutations, it has consequences that the mechanism does not need.

\subsection{Positivity (A3)}\label{subsec:A3}

Positivity intervenes in two ways. The first one we already know: at a fixed point, (A4) is written $\kappa(z)^2=K$, and (A3) chooses the root $\kappa(z)=+\sqrt K$; on it rest Proposition~\ref{prop:param}, the classification (Theorem~\ref{thm:classification}) and the definition of $C^\ast$. The second has to do with the levels of the insensitive distributions, and it is made precise by the following proposition: without positivity, the levels can leave the interval $(0,1)$, or not exist.

\begin{proposition}[What positivity does]\label{prop:A3}
Let $Z$ be finite and non-empty, $\sigma$ an involution of $Z$ and $\kappa:Z\to\mathbb R\setminus\{0\}$ with $\kappa(z)\kappa(\sigma z)=K$ for every $z$, and assume \textup{(B1)}, \textup{(B2)} and \textup{(H1)}.
\begin{enumerate}[label=\textup{(\alph*)}]
\item If $K<0$, no distribution is insensitive.
\item If $K>0$, $\kappa$ has constant sign $\varepsilon_O$ on each orbit $O$. If $\varepsilon_O=+1$, $O$ carries a unique insensitive distribution supported on it, at level $C^\ast=1/(1+\sqrt K)$. If $\varepsilon_O=-1$ and $K\ne1$, it carries a unique one, at level $1/(1-\sqrt K)\notin[0,1]$; if $\varepsilon_O=-1$ and $K=1$, it carries none.
\item Consequently, \textup{(A3)} holds if and only if every orbit carries an insensitive distribution whose level is in $(0,1)$.
\end{enumerate}
\end{proposition}

\begin{proof}
(a) If $K<0$, there are no fixed points, since $\kappa(z)^2=K$ is impossible, and on each free orbit $\kappa$ takes values of opposite signs. By Theorem~\ref{thm:master}(i), no orbit can be charged by an insensitive distribution.

(b) If $K>0$, the two values of $\kappa$ on a free orbit have the same sign, and on every orbit $\kb_O=\sqrt K$. By Theorem~\ref{thm:master}, an orbit carries an insensitive distribution exactly at the level $c$ with $(1-c)/c=\varepsilon_O\sqrt K$, which is $1/(1+\sqrt K)$ for $\varepsilon_O=1$, is $1/(1-\sqrt K)$ for $\varepsilon_O=-1$ and $K\neq1$, and does not exist for $\varepsilon_O=-1$ and $K=1$. The uniqueness is the last statement of the theorem, with $n_c\ge1$ cycles of which only $O$ is charged. Finally, $1/(1-\sqrt K)>1$ if $\sqrt K<1$ and $1/(1-\sqrt K)<0$ if $\sqrt K>1$.

(c) Under (A3), every orbit has level $C^\ast\in(0,1)$ by (b). Conversely, if (A3) fails, then either $K<0$, and no orbit carries an insensitive distribution, or $K>0$ and some orbit has $\varepsilon_O=-1$, and by (b) it carries none at a level in $(0,1)$.
\end{proof}

In Countermodel~\ref{cm:A3}, the only level of the orbit is $1/(1-\sqrt6)<0$. The positivity of $\pi$ plays the same role as the positivity of $\kappa$: for signed vectors instead of distributions, the computation in the proof of Theorem~\ref{thm:master} also admits, on the cycles of even length, the root $(1-c)/c=-\varepsilon_O\kb_O$, with $\pi$ alternating in sign along the cycle.

\subsection{The involution (A2)}\label{subsec:A2}

Theorem~\ref{thm:master} and Remark~\ref{rem:notidle} show that the mechanism of insensitivity does not need (A2). To find out what (A2) does, we keep the pointwise condition on the product and let $\sigma$ be an arbitrary bijection.

\begin{proposition}[Weights on a permutation]\label{prop:permweights}
Let $\sigma$ be a bijection of a finite set $Z$ and $\kappa>0$ with $\kappa(z)\kappa(\sigma z)=K$ for every $z$. Then $\kappa\circ\sigma^2=\kappa$. On every cycle of odd length, $\kappa\equiv\sqrt K$, and on those of even length, $\kappa$ alternates between two values $\theta$ and $K/\theta$, with $\theta>0$ arbitrary. Consequently, for fixed $(Z,\sigma,K)$, the admissible weights are in bijection with $(\mathbb R_{>0})^{e(\sigma)}$, and every cycle has $\kb_O=\sqrt K$.
\end{proposition}

\begin{proof}
We have $\kappa(\sigma^2z)=K/\kappa(\sigma z)=\kappa(z)$. Along a cycle $z_0$, $z_1=\sigma z_0$, \dots, the values are therefore $\theta,K/\theta,\theta,K/\theta,\dots$, with $\theta=\kappa(z_0)$. If the length is odd, closing the cycle forces $\theta=K/\theta$, hence $\theta=\sqrt K$. If it is even, the cycle closes for every $\theta>0$. The geometric mean is $\sqrt K$ in both cases.
\end{proof}

For an involution, the cycles of even length are exactly the free orbits, so $e(\sigma)=k$ and the proposition is Proposition~\ref{prop:param}: one free parameter for each free orbit. On the other hand, for a general permutation, the free parameters are the even cycles, and the odd cycles of length at least $3$ are rigid, like the fixed points.

\begin{theorem}[Separatrix and response rank for a permutation]\label{thm:perm}
Let $\sigma$ be a bijection of a non-empty finite set $Z$ with $|Z|=m$ and $\kappa>0$ with $\kappa(z)\kappa(\sigma z)=K$, and assume \textup{(B1)}, \textup{(B2)}, \textup{(H1)} and \textup{(H2)}. Then:
\begin{enumerate}[label=\textup{(\alph*)}]
\item the insensitive distributions are exactly the elements of $\Sbar_\sigma=\{\pi\in\Dbar:\sqrt K\,\pi_{\sigma z}=\kappa(z)\pi_z\ \text{for every }z\}$, all at level $C^\ast$, and $\dim\Sbar_\sigma=\nu(\sigma)-1$;
\item the response rank, defined at an interior point of $\Sbar_\sigma$ as in Section~\ref{sec:rank}, is $\rresp=m-\nu(\sigma)$, the codimension of $\Sbar_\sigma$ in the simplex.
\end{enumerate}
\end{theorem}

\begin{proof}
(a) By Proposition~\ref{prop:permweights}, $\kb_O=\sqrt K$ for every cycle, so Theorem~\ref{thm:master} applies with the single level $(1-c)/c=\sqrt K$, and condition (ii) is the relation that defines $\Sbar_\sigma$. There are $\nu(\sigma)$ cycles, and each one contributes a vertex.

(b) At an interior point $\pi^\ast\in\Sbar_\sigma$, $\langle\pi^\ast,u\rangle/\langle\pi^\ast,s\rangle=C^\ast$ by (a), so \eqref{eq:psi} applies. The vector $u(\gamma)-C^\ast s(\gamma)$ is a positive multiple of $\psi(\gamma)$, and by (B2) its coordinate at $z$ is $\sum_jh_j(\gamma)\bigl[(1-C^\ast)A_j(z)-C^\ast\kappa(z)A_j(\sigma z)\bigr]=\sum_jh_j(\gamma)\,(TL_{C^\ast}e_z)_j$, where $e_z$ is the vector of the canonical basis of $\mathbb R^Z$. As in the proof of Theorem~\ref{thm:rankM}, (H1) gives that the subspace spanned by these vectors is the image of the transpose of $TL_{C^\ast}$, so $\rresp=\rank TL_{C^\ast}$, and (B1) gives $\rank TL_{C^\ast}=\rank L_{C^\ast}$. Now, $L_{C^\ast}x=0$ if and only if $\sqrt K\,x_{\sigma z}=\kappa(z)x_z$ for every $z$. This system has a solution space of dimension one on each cycle, by the consistency $\prod_O\kappa=\sqrt K^{\,|O|}$. Therefore, $\dim\ker L_{C^\ast}=\nu(\sigma)$ and $\rresp=m-\nu(\sigma)$. Computing the span modulo constants changes nothing: it is contained in $\operatorname{im}L_{C^\ast}^{\mathsf T}=(\ker L_{C^\ast})^\perp$, and $\mathbf 1$ is not in it, because $\ker L_{C^\ast}$ contains vectors with positive coordinates.
\end{proof}

\begin{corollary}[What the involution does]\label{cor:A2}
Under the hypotheses of Theorem~\ref{thm:perm}, the following are equivalent:
\begin{enumerate}[label=\textup{(\roman*)}]
\item $\sigma$ is an involution;
\item $\rresp=e(\sigma)$, that is, the response rank is equal to the number of free parameters of the weight (Proposition~\ref{prop:permweights});
\item for every cycle $O$ of $\sigma$, the block of $L_{C^\ast}$ on $O$ has rank at most $1$ (the map $L_{C^\ast}$ is block diagonal according to the cycles).
\end{enumerate}
\end{corollary}

\begin{proof}
The block of $L_{C^\ast}$ on a cycle $O$ has rank $|O|-1$, by the proof of Theorem~\ref{thm:perm}(b), so $O$ contributes $|O|-1$ to $\rresp=m-\nu(\sigma)=\sum_O(|O|-1)$, and $1$ or $0$ to $e(\sigma)$ according to whether $|O|$ is even or odd. The difference $|O|-1-[|O|\text{ even}]$ is $0$ for $|O|\in\{1,2\}$ and at least $2$ for $|O|\ge3$; it is never negative. So $\rresp=e(\sigma)$ if and only if every cycle has length at most $2$, which is (i), and also (iii).
\end{proof}

Condition (A2) is not necessary, therefore, neither for $C^\ast$ to exist nor for it to be universal. What it guarantees is that the response is local to the orbits and corresponds one to one with the moduli of the weight: each free orbit carries exactly one deformation parameter and exactly one response direction. For a $3$-cycle, the weight is rigid but the response has rank $2$; for a $4$-cycle, there is one parameter and the response has rank $3$. The equality $\rresp=k$ of Theorem~\ref{thm:rankM} is the involutive case of $\rresp=m-\nu(\sigma)$, and the twisted antisymmetry of Lemma~\ref{lem:antisymmetry} is the form that this correspondence takes when $\sigma^2=\mathrm{id}$.

\subsection{The full-rank condition (B1)}\label{subsec:B1}

Theorems~\ref{thm:rankM} and~\ref{thm:levelset} show that (B1) has two layers.
\begin{itemize}[nosep]
\item The condition $\rank M=k$, weaker than (B1), gives at the same time the maximal response rank and the identification of $\Sbar$ with the $C^\ast$-level set.
\item Full rank gives, moreover, that no distribution is insensitive at a level different from $C^\ast$ (Theorem~\ref{thm:master}, since every orbit has $\kb_O=\sqrt K$). Example~\ref{ex:B1} shows that the first layer does not imply this.
\end{itemize}
Moreover, (B1) implies the finiteness of $Z$ (Theorem~\ref{thm:independence}(b)), and Countermodel~\ref{cm:B1} shows that it is independent of the other conditions. On the other hand, (B1) is stronger than what the response-rank theorem needs, and for the characterization of neutrality it is sufficient, but not necessary: with two fixed points of equal amplitude, linearly independent of the amplitudes of a free orbit, (B1) fails and the insensitive distributions are still exactly $\Sbar$; in this example, at every level $c\ne C^\ast$, the kernel of $TL_c$ is the line spanned by $e_{z_3}-e_{z_4}$, where $z_3$ and $z_4$ are the fixed points, except at $c=1/(1-\sqrt K)$ (when $K\ne1$), where it also contains a vector supported on the free orbit with coordinates of both signs, and therefore it contains no distribution. The characterization needs two conditions: at level $C^\ast$, $\rank M=k$ (Theorem~\ref{thm:levelset}), and, at the other levels, $TL_c\pi\ne0$ for $\pi\in\Dbar$ (Lemma~\ref{lem:reduction}); to describe the second one in terms of the amplitudes is an open question (Section~\ref{sec:conclusions}).

\subsection{The duality (B2)}\label{subsec:B2}

Without (B2), making a given distribution insensitive is easy, and, when $N>m$, the distribution obtained is, generically, among these perturbations, isolated.

\begin{proposition}[Neutrality without duality]\label{prop:cheap}
Let $N\ge2$, $m\ge2$, $A_j>0$, $\pi$ an interior distribution and $\beta>0$. Then there exist positive functions $B_j$ such that $\pi$ is insensitive at level $1/(1+\beta)$ and no vector $\bB(z)$ is proportional to any vector $\bA(w)$. In particular, \textup{(B2)} fails for every choice of $(\sigma,\kappa)$.
\end{proposition}

\begin{proof}
Let $\mathcal D=\{D:Z\to\mathbb R^N:\ \sum_z\pi_zD(z)=0\}$ and let us put $\bB(z)=\beta\bA(z)+D(z)$ with $D\in\mathcal D$. Then $\langle\pi,s\rangle=(1+\beta)\langle\pi,u\rangle+\sum_jh_j\sum_z\pi_zD_j(z)=(1+\beta)\langle\pi,u\rangle$, so $\pi$ is insensitive at level $1/(1+\beta)$. Since $m\ge2$, the projection $D\mapsto D(z)$ maps $\mathcal D$ onto $\mathbb R^N$ for each $z$. For fixed $z,w$, the condition $\bB(z)\in\mathbb R\bA(w)$ is written $D(z)\in\mathbb R\bA(w)-\beta\bA(z)$, an affine line of $\mathbb R^N$. Its preimage by the surjective linear map $D\mapsto D(z)$ is an affine subspace of $\mathcal D$, proper because $N\ge2$. A finite union of proper affine subspaces of $\mathcal D$ contains no ball, so every ball around $0$ contains some $D$ outside all of them. Taking the ball small enough so that $\bB=\beta\bA+D>0$, this $D$ has the required properties.
\end{proof}

\begin{proposition}[Accidental neutrality is isolated]\label{prop:isolated}
In the situation of Proposition~\ref{prop:cheap}, assume moreover $N>m$ and \textup{(H1)}. Then there exists an open and dense subset $\mathcal G\subset\mathcal D$, whose complement has Lebesgue measure zero, such that for every $D\in\mathcal G$ the distribution $\pi$ is the only insensitive distribution for $(A,\,B=\beta A+D)$, at any level.
\end{proposition}

The proof, a dimension count for semialgebraic sets, is given in Appendix~\ref{app:isolated}.

\begin{remark}[Structural and accidental neutrality]\label{rem:structural}
The set of the $D$ excluded in the proof of Proposition~\ref{prop:cheap} has open and dense complement in $\mathcal D$, and the same happens with the complement of $\mathcal G$; their intersection is open and dense and meets the ball in which $\bB>0$. Thus, a single $D$ realizes the two conclusions: $B>0$, (B2) fails for every $(\sigma,\kappa)$, and $\pi$ is insensitive and isolated. If moreover $h_j>0$ for every $j$, then $u>0$ and $s>0$, and (H2) holds. The condition $N>m$ is sufficient for this generic argument, and it cannot simply be dropped \cite{ZhangMa2026}: if $2\le N<m$, then for every perturbation that satisfies (H2) the distribution $\pi$ is never isolated; if $N=m$ and $\rank A\ge m-1$, under (H1) and with non-negative spectral functions that do not all vanish at any $\gamma$, every number of insensitive distributions between $1$ and $\rank A$ occurs on non-empty relatively open sets of perturbations arbitrarily close to $0$, so that, when $\rank A\ge2$, uniqueness of $\pi$ is neither generic nor exceptional. The case $N=m$ with $\rank A\le m-2$ is not covered. Under the axioms, on the other hand, the insensitive distributions form the simplex $\Sbar$ of dimension $f+k-1$, at a level determined only by the skeleton (Theorem~\ref{thm:characterisation}). The axioms do not explain neutrality as such, which is easy to obtain; they explain neutrality organized orbit by orbit, at a common level, independent of the spectral mode and stable in a family of the expected dimension.
\end{remark}

\subsection{Summary}

Together with Theorem~\ref{thm:characterisation}, these results determine the role of each axiom. In the table, (A1), (H1) and (H2) hold, and $\sigma$ is a bijection; (A3) and (B2) are also imposed, except in the rows that concern them. The additional hypotheses are indicated in the first column, and the cited result gives the complete hypotheses. The rows marked with $\Leftrightarrow$ are equivalences under these hypotheses; the others describe a role established by results in one direction only and by examples.

\begin{center}
\small
\begin{tabular}{@{}>{\raggedright\arraybackslash}p{0.30\textwidth}>{\raggedright\arraybackslash}p{0.44\textwidth}>{\raggedright\arraybackslash}p{0.18\textwidth}@{}}
\toprule
Axiom, with its specific hypotheses & Role or characterization & Reference\\
\midrule
(A4); given (A2), (B1) & $\Leftrightarrow$ there exists an interior insensitive distribution & Cor.~\ref{cor:A4}\\
(A2); given the pointwise condition on the product, (B1) & $\Leftrightarrow$ $\rresp$ is equal to the number of moduli of the weight & Cor.~\ref{cor:A2}\\
(A3); given (A2), (A4) with $\kappa\neq0$, (B1) & $\Leftrightarrow$ every orbit carries an insensitive distribution at a level in $(0,1)$ & Prop.~\ref{prop:A3}\\
$\rank M=k$; given (A2)--(A4), without (B1) & $\Leftrightarrow$ $\rresp=k$ $\Leftrightarrow$ $C^\ast$-level set $=\Sbar$ & Thm.~\ref{thm:levelset}\\
(B1); given (A2)--(A4) & excludes insensitivity at levels different from $C^\ast$, and implies (A1) & Thm.~\ref{thm:master}, Ex.~\ref{ex:B1}, Thm.~\ref{thm:independence}\\
(B2); with $\bA>0$, $N,m\ge2$ ($N>m$ for the isolation), without $(\sigma,\kappa)$ fixed & without it, the insensitivity of a distribution is easy to obtain and, generically, isolated & Props.~\ref{prop:cheap}, \ref{prop:isolated}\\
\bottomrule
\end{tabular}
\end{center}

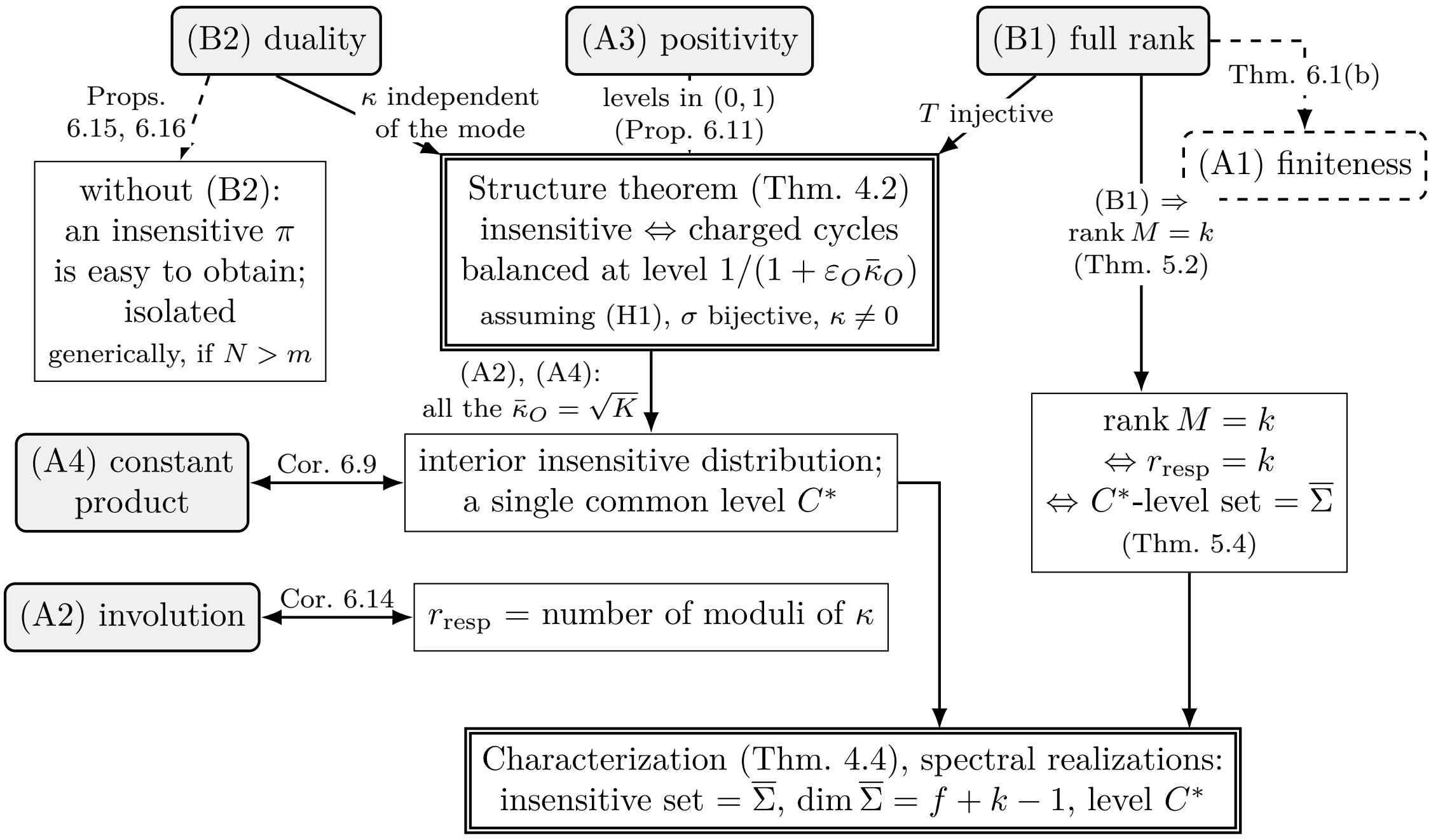
\begin{figure}[!htb]
\centering
\begin{tikzpicture}[
  font=\small,
  ax/.style={draw,rounded corners=3pt,thick,align=center,fill=gray!12,minimum height=7mm,inner xsep=4pt},
  res/.style={draw,align=center,minimum height=7mm,inner sep=4pt},
  mech/.style={draw,double,thick,align=center,inner sep=5pt},
  imp/.style={-{Latex[length=2.2mm]},thick},
  eqv/.style={{Latex[length=2.2mm]}-{Latex[length=2.2mm]},thick},
  role/.style={-{Latex[length=2.2mm]},thick,dashed},
  lab/.style={font=\scriptsize,fill=white,inner sep=1.5pt,align=center}
]
\node[ax] (B2) at (-4.6,0) {(B2) duality};
\node[ax] (A3) at (-0.3,0) {(A3) positivity};
\node[ax] (B1) at (3.9,0) {(B1) full rank};
\node[mech] (T) at (-0.3,-2.2) {Structure theorem (Thm.~\ref{thm:master})\\ insensitive $\Leftrightarrow$ charged cycles\\ balanced at level $1/(1+\varepsilon_O\kb_O)$\\[1pt] {\scriptsize assuming (H1), $\sigma$ bijective, $\kappa\neq0$}};
\draw[imp] (B2.south) -- node[lab,right=1pt,pos=0.45]{$\kappa$ independent\\ of the mode} (T.north west);
\draw[imp] (A3.south) -- node[lab]{levels in $(0,1)$\\ (Prop.~\ref{prop:A3})} (T.north);
\draw[imp] (B1.south) ++(-0.6,0) -- node[lab]{$T$ injective} (T.north east);
\node[res] (R0) at (-5.6,-2.4) {without (B2):\\ an insensitive $\pi$\\ is easy to obtain;\\ isolated\\ {\scriptsize generically, if $N>m$}};
\draw[role] (B2.south) ++(-0.7,0) -- node[lab,left=1pt,pos=0.45]{Props.\\ \ref{prop:cheap}, \ref{prop:isolated}} (R0.north);
\node[ax,dashed,fill=none] (A1) at (6.1,-1.3) {(A1) finiteness};
\draw[role] (B1.east) -| node[lab,pos=0.7]{Thm.~\ref{thm:independence}(b)} (A1.north);
\node[ax] (A4) at (-6.1,-4.6) {(A4) constant\\ product};
\node[res] (R2) at (-0.7,-4.6) {interior insensitive distribution;\\ a single common level $C^\ast$};
\node[ax] (A2) at (-6.1,-6.0) {(A2) involution};
\node[res] (R3) at (-0.7,-6.0) {$\rresp$ = number of moduli of $\kappa$};
\draw[eqv] (A4) -- node[lab,above=1pt,fill=none]{Cor.~\ref{cor:A4}} (R2);
\draw[eqv] (A2) -- node[lab,above=1pt,fill=none]{Cor.~\ref{cor:A2}} (R3);
\draw[imp] (T.south -| R2.north) -- node[lab,left=2pt,fill=none]{(A2), (A4):\\ all the $\kb_O=\sqrt K$} (R2.north);
\node[res] (R4) at (4.9,-4.6) {$\operatorname{rank}M=k$\\ $\Leftrightarrow \rresp=k$\\ $\Leftrightarrow$ $C^\ast$-level set $=\Sbar$\\ {\scriptsize (Thm.~\ref{thm:levelset})}};
\coordinate (b1s) at ($(B1.south)+(0.5,0)$);
\draw[imp] (b1s) -- node[lab,pos=0.5]{(B1) $\Rightarrow$\\ $\operatorname{rank}M=k$\\ (Thm.~\ref{thm:rankM})} (b1s |- R4.north);
\node[res,double,thick] (R5) at (1.4,-7.7) {Characterization (Thm.~\ref{thm:characterisation}), spectral realizations:\\ insensitive set $=\Sbar$, $\dim\Sbar=f+k-1$, level $C^\ast$};
\draw[imp] (R2.east) -- (2.3,-4.6) -- (2.3,-7.7 |- R5.north);
\draw[imp] (R4.south) -- (R4.south |- R5.north);
\end{tikzpicture}
\caption{How the axioms act. The shaded boxes are the axioms; those with a double frame are the structure theorem and the characterization. The simple arrows are implications, labelled with the property that they contribute or with the result that proves them. The double-headed arrows are equivalences, under the hypotheses of the cited result. The dashed arrows collect what happens without (B2), and that finiteness follows from (B1).}
\label{fig:axioms}
\end{figure}

The table does not say that the axioms are necessary and sufficient for the phenomenon of invariance; in that form, the claim would be false. Proposition~\ref{prop:cheap} shows that the insensitivity of a single distribution needs none of them, and Theorem~\ref{thm:master} shows that structural insensitivity survives the failure of (A2) and of the pointwise form of (A4). The correct statements are four equivalences, each one between an axiom (or the condition $\rank M=k$) and a structural property of the insensitive set or of the response, and two roles, for (B1) and (B2), established by results in one direction only and by examples.


\FloatBarrier
\section{The category of skeletons}\label{sec:category}

The previous sections deal with a single structure; in this one we consider the class of all skeletons, whose operations have a direct reading: the product of skeletons comes from two independent systems run side by side (Section~\ref{subsec:products-complete}), and the disjoint union puts side by side two skeletons of the same degree. By Proposition~\ref{prop:complete}, every skeleton is complete, so that the constructions of this section depend only on the skeleton; we will come back to complete structures and spectral realizations in Section~\ref{subsec:products-complete}.

\subsection{Operations}

\begin{definition}[Product and disjoint union]\label{def:operations}
For skeletons $\cE_i=(Z_i,\sigma_i,\kappa_i)$ of degrees $K_i$, $i=1,2$, the \emph{product} is
\[
\cE_1\times\cE_2=(Z_1\times Z_2,\ \sigma_1\times\sigma_2,\ \kappa_1\otimes\kappa_2),
\]
with $(\sigma_1\times\sigma_2)(z,w)=(\sigma_1z,\sigma_2w)$ and $(\kappa_1\otimes\kappa_2)(z,w)=\kappa_1(z)\kappa_2(w)$, of degree $K_1K_2$. If $K_1=K_2=K$, the \emph{disjoint union} $\cE_1\sqcup\cE_2$ has sites $Z_1\sqcup Z_2$, with the involution and the weight of each part, and degree $K$.
\end{definition}

\begin{proposition}[The operations]\label{prop:operations}
\leavevmode
\begin{enumerate}[label=\textup{(\alph*)}]
\item $\cE_1\times\cE_2$ is a skeleton of degree $K_1K_2$, and $r_{(z,w)}=r_zr_w$. Equivalently, the logit of $C^\ast$, $\log\big(C^\ast/(1-C^\ast)\big)$, is additive: $C^\ast_{12}/(1-C^\ast_{12})=\prod_iC^\ast_i/(1-C^\ast_i)$.
\item The product of two free orbits $O_1=\{z,\sigma_1z\}$ and $O_2=\{w,\sigma_2w\}$, with $z$ and $w$ chosen so that $r_z,r_w\ge1$, decomposes into the two free orbits $\{(z,w),(\sigma_1z,\sigma_2w)\}$ and $\{(z,\sigma_2w),(\sigma_1z,w)\}$, whose ratios are $t_{O_1}+t_{O_2}$ and $|t_{O_1}-t_{O_2}|$. The product of a free orbit and a fixed point is a free orbit of the same ratio, and the product of two fixed points is a fixed point. In particular, $f_{12}=f_1f_2$ and $k_{12}=(m_1m_2-f_1f_2)/2$.
\item If $Z_1$ and $Z_2$ are not empty and $K_1\ne K_2$, no skeleton structure on $Z_1\sqcup Z_2$ restricts to $\cE_1$ and to $\cE_2$; if $Z_1$ is empty, the sites $Z_1\sqcup Z_2$, with the involution and the weight of $\cE_2$, form a skeleton of degree $K_2$ isomorphic to $\cE_2$, and likewise if $Z_2$ is empty.
\end{enumerate}
\end{proposition}

\begin{proof}
(a) $\kappa_1(z)\kappa_2(w)\kappa_1(\sigma_1z)\kappa_2(\sigma_2w)=K_1K_2$, and $r_{(z,w)}^2=r_z^2r_w^2$. The statement on $C^\ast$ is $1/\sqrt{K_1K_2}=(1/\sqrt{K_1})(1/\sqrt{K_2})$, since $C^\ast/(1-C^\ast)=1/\sqrt K$. (b) The orbits of $\sigma_1\times\sigma_2$ in $O_1\times O_2$ are the two indicated pairs, and $\log r$ takes the values $\pm(\log r_z+\log r_w)$ on the first and $\pm(\log r_z-\log r_w)$ on the second. The other cases are immediate, and the counts follow from $m_{12}=m_1m_2$. (c) The product on the orbits must be constant on $Z_1\sqcup Z_2$; for non-empty parts it takes the values $K_1$ and $K_2$. The empty case is clear.
\end{proof}

Part (b) is the origin of almost all the arithmetic of the class \cite[Remark~2.3]{PaperVIII}. The one-point skeleton $\cI$, with $\kappa=1$ and degree $1$, is the neutral element of the product, and the empty skeleton is absorbing: $\emptyset_{K}\times\cE=\emptyset_{KK'}$ for $\cE$ of degree $K'$.

\subsection{Morphisms}

\begin{definition}[Morphisms]\label{def:morphism}
A \emph{morphism} $\phi:\cE_1\to\cE_2$ between skeletons of the same degree is a map $\phi:Z_1\to Z_2$ such that $\phi\circ\sigma_1=\sigma_2\circ\phi$ and $\kappa_2\circ\phi=\kappa_1$.
\end{definition}

For non-empty $Z_1$, the condition on the degrees is automatic: $K_1=\kappa_1(z)\kappa_1(\sigma_1z)=\kappa_2(\phi z)\kappa_2(\sigma_2\phi z)=K_2$. It is only needed for the empty skeletons, whose degree is a datum.

\begin{proposition}[Morphisms act orbit by orbit]\label{prop:morphisms}
Let $\phi:\cE_1\to\cE_2$ be a morphism.
\begin{enumerate}[label=\textup{(\alph*)}]
\item $r_{2,\phi(z)}=r_{1,z}$ for every $z\in Z_1$.
\item $\phi$ sends fixed points to fixed points. On a free orbit $O$ it is either a bijection onto a free orbit of the same ratio or, only if $t_O=0$, a map onto a fixed point.
\item Conversely, every map defined orbit by orbit as in \textup{(b)}, with the bijections chosen so that the quotients are preserved, is a morphism.
\end{enumerate}
\end{proposition}

\begin{proof}
(a) $r_{1,z}^2=\kappa_1(\sigma_1z)/\kappa_1(z)=\kappa_2(\sigma_2\phi z)/\kappa_2(\phi z)=r_{2,\phi z}^2$, and the quotients are positive. (b) If $\sigma_1z=z$, then $\sigma_2\phi z=\phi z$. If $O=\{z,\sigma_1z\}$ is free, its image $\{\phi z,\sigma_2\phi z\}$ is an orbit. If it is a fixed point, then $r_{2,\phi z}=1$, so $r_{1,z}=1$ by (a), that is, $t_O=0$; otherwise, it is a free orbit with the same quotients, hence with the same ratio. (c) Such a map commutes with the involutions by construction, and it preserves $\kappa$ because $\kappa=\sqrt K\,r^{-1}$ at every site (Proposition~\ref{prop:param}).
\end{proof}

The skeletons, with their morphisms, form a category, which we denote by $\Sk$, in which maps are composed and the identities are the identity maps; it is clear that composition preserves the conditions of Definition~\ref{def:morphism}. Since morphisms preserve the degree, $\Sk$ is the disjoint union of its full subcategories $\Sk_K$, formed by the skeletons of degree $K$, and an isomorphism is nothing more than a bijective morphism, since its inverse is also a morphism. In \cite{PaperVI} this category was denoted $\mathsf{SDS}$; here we use $\Sk$ because its objects are skeletons.

\subsection{Limits and colimits}

By Proposition~\ref{prop:param}, a skeleton of degree $K$ can be identified with a finite set $Z$ with the action of $C_2=\{1,\tau\}$ in which $\tau$ acts by $\sigma$, and an equivariant map $\ell=\log r:Z\to\mathbb R$, where $\tau$ acts on $\mathbb R$ by $x\mapsto-x$. A map that commutes with the involutions preserves $\kappa$ if and only if it preserves $\ell$, so $\Sk_K$ is isomorphic to the category of finite $C_2$-sets over $\mathbb R$, the empty one included \cite[Proposition~6.1]{PaperVIII}. The limits and colimits of $\Sk_K$ could be deduced from this description, but we prefer to prove them directly.

\begin{proposition}[Limits and colimits in a fixed degree]\label{prop:limits}
Let us fix $K>0$.
\begin{enumerate}[label=\textup{(\alph*)}]
\item $\emptyset_K$ is an initial object of $\Sk_K$, and the disjoint union is a coproduct. Thus, $\Sk_K$ has all finite coproducts.
\item $\Sk_K$ has coequalizers and, therefore, all finite colimits.
\item $\Sk_K$ has pullbacks and equalizers. The pullback of $\phi_i:\cE_i\to\cE_3$, $i=1,2$, is $\{(z,w):\phi_1z=\phi_2w\}$ with the restrictions of $\sigma_1\times\sigma_2$ and of $\kappa_1\circ\mathrm{pr}_1$; the equalizer of $\phi,\phi':\cE_1\to\cE_2$ is $\{z:\phi z=\phi'z\}$ with the restricted structure.
\item $\Sk_K$ has binary products: the product of $\cE_1$ and $\cE_2$ in $\Sk_K$ is $\cE_1\times_K\cE_2=\{(z,w):\kappa_1(z)=\kappa_2(w)\}$, with the restriction of $\sigma_1\times\sigma_2$ and the weight $\kappa_1(z)$.
\item $\Sk_K$ has no terminal object.
\end{enumerate}
\end{proposition}

\begin{proof}
(a) There is exactly one map from the empty set, and it is a morphism. Given morphisms $\phi_i:\cE_i\to\mathcal T$, the map $\phi_1\sqcup\phi_2$ is the only morphism from $\cE_1\sqcup\cE_2$ that restricts to them, and the inclusions are morphisms.

(b) Let $\phi,\phi':\cE_1\to\cE_2$, and let $\sim$ be the equivalence relation on $Z_2$ generated by the pairs $(\phi z,\phi'z)$, $z\in Z_1$. The set of generating pairs is stable under $\sigma_2\times\sigma_2$, since $\sigma_2\phi z=\phi\sigma_1z$ and $\sigma_2\phi'z=\phi'\sigma_1z$, so $z\sim w$ implies $\sigma_2z\sim\sigma_2w$. The weight is constant on the generating pairs, since $\kappa_2(\phi z)=\kappa_1(z)=\kappa_2(\phi'z)$, and, therefore, on the classes, so that $\sigma_2$ and $\kappa_2$ pass to the quotient $Z_2/{\sim}$, which is a skeleton of degree $K$ (it is a quotient by a congruence, Proposition~\ref{prop:quotients}). The projection $p:\cE_2\to\cE_2/{\sim}$ is a morphism with $p\phi=p\phi'$. If $\chi:\cE_2\to\mathcal T$ is a morphism with $\chi\phi=\chi\phi'$, then $\chi$ is constant on the classes, and the induced map $\bar\chi$ on $Z_2/{\sim}$, which is the only one with $\bar\chi p=\chi$, commutes with the involutions and preserves the weights, because $\chi$ does. Since there are finite coproducts and coequalizers, there are all finite colimits.

(c) The set $P=\{(z,w):\phi_1z=\phi_2w\}$ is stable under $\sigma_1\times\sigma_2$, because $\phi_1\sigma_1z=\sigma_3\phi_1z=\sigma_3\phi_2w=\phi_2\sigma_2w$. On $P$, $\kappa_1(z)=\kappa_3(\phi_1z)=\kappa_3(\phi_2w)=\kappa_2(w)$, so the weight $\kappa_P(z,w)=\kappa_1(z)$ satisfies $\kappa_P\kappa_P\circ\sigma=K$, and the two projections are morphisms. Given morphisms $\alpha_i:\mathcal T\to\cE_i$ with $\phi_1\alpha_1=\phi_2\alpha_2$, the map $x\mapsto(\alpha_1x,\alpha_2x)$ is the only map into $P$ compatible with the projections, and it is a morphism. The set $P$ can be empty, and then the pullback is $\emptyset_K$. The equalizer is analogous.

(d) The set $Q=\{(z,w):\kappa_1(z)=\kappa_2(w)\}$ is stable under $\sigma_1\times\sigma_2$, because $\kappa_1(\sigma_1z)=K/\kappa_1(z)=K/\kappa_2(w)=\kappa_2(\sigma_2w)$, and the weight $\kappa_Q(z,w)=\kappa_1(z)=\kappa_2(w)$ makes the two projections morphisms. A pair of morphisms $\alpha_i:\mathcal T\to\cE_i$ satisfies $\kappa_1(\alpha_1x)=\kappa_{\mathcal T}(x)=\kappa_2(\alpha_2x)$, so $x\mapsto(\alpha_1x,\alpha_2x)$ is the only morphism into $Q$ compatible with the projections.

(e) A terminal object $\mathcal T$ would receive a morphism from the skeleton with one free orbit of ratio $t$, for every $t>0$, and then, by Proposition~\ref{prop:morphisms}, $\mathcal T$ would contain a free orbit of ratio $t$ for every $t>0$, which is impossible, since $Z_{\mathcal T}$ is finite.
\end{proof}

Without the empty skeleton, parts (a), (c) and (d), and the existence of all finite colimits in (b), fail. For example, a fixed point and a free orbit of ratio $0$, both included in their disjoint union, do not admit any pair of morphisms from a common source whose compositions with the inclusions coincide, so their pullback over the union does not exist, while, if $\emptyset_K$ is admitted, it is $\emptyset_K$. In the same way, the product in $\Sk_K$ of a fixed point and a free orbit of ratio $t>0$ is empty. The product $\times_K$ of part (d) is the categorical product of $\Sk_K$, and it is different from the product of Definition~\ref{def:operations}, which changes the degree to $K^2$ and multiplies the weights. In the language of $C_2$-sets over $\mathbb R$, $\times_K$ is the fibre product over $\mathbb R$, while $\times$ adds the values of $\ell$. This description also explains part (e): in the category of all $C_2$-sets over $\mathbb R$, the terminal object is $\mathbb R$ itself, which is not finite.

\subsection{The graded monoidal structure}

On morphisms, the product is defined by $(\phi_1\times\phi_2)(z,w)=(\phi_1z,\phi_2w)$. If $\phi_i:\cE_i\to\cE_i'$ are morphisms, then $\phi_1\times\phi_2$ commutes with $\sigma_1\times\sigma_2$ and $\sigma_1'\times\sigma_2'$, and
\[
(\kappa_1'\otimes\kappa_2')(\phi_1z,\phi_2w)=\kappa_1'(\phi_1z)\kappa_2'(\phi_2w)=\kappa_1(z)\kappa_2(w),
\]
so it is a morphism. The product is compatible with composition and with identities, because the cartesian product of maps is; therefore, $\times:\Sk\times\Sk\to\Sk$ is a bifunctor.

\begin{theorem}[Graded symmetric monoidal structure]\label{thm:monoidal}
$(\Sk,\times,\cI)$ is a symmetric monoidal category. The associativity, unit and symmetry isomorphisms are the canonical bijections
\[
(Z_1\times Z_2)\times Z_3\to Z_1\times(Z_2\times Z_3),\quad
\{\ast\}\times Z\to Z,\quad
Z\times\{\ast\}\to Z,\quad
Z_1\times Z_2\to Z_2\times Z_1 .
\]
The structure is graded by the multiplicative group $\mathbb R_{>0}$: the product sends $\Sk_{K_1}\times\Sk_{K_2}$ to $\Sk_{K_1K_2}$, morphisms preserve the degree, and $\cI$ has degree $1$. Moreover, $\cE\times(\cE_1\sqcup\cE_2)\cong(\cE\times\cE_1)\sqcup(\cE\times\cE_2)$ for $\cE_1,\cE_2$ of the same degree, naturally in the three variables.
\end{theorem}

\begin{proof}
Let $U:\Sk\to\mathsf{Set}$ be the functor that forgets the involution and the weight. It is faithful, and it satisfies $U(\cE_1\times\cE_2)=U\cE_1\times U\cE_2$, $U(\phi_1\times\phi_2)=U\phi_1\times U\phi_2$ and $U\cI=\{\ast\}$.

In the first place, the canonical bijections are morphisms. For the associator, $((z,w),x)\mapsto(z,(w,x))$ commutes with the product involutions, which act coordinate by coordinate, and preserves the weights, since the two sides have weight $\kappa_1(z)\kappa_2(w)\kappa_3(x)$. The unit bijections preserve the weights because the weight of $\cI$ is $1$, and the symmetry preserves them because the product of real numbers is commutative. All of them are bijective, hence isomorphisms.

In the second place, they are natural. A naturality square in $\Sk$ is a pair of morphisms with the same source and the same target, and, since $U$ is faithful, it commutes if its image by $U$ commutes; this image is the naturality square of the corresponding canonical bijection in $(\mathsf{Set},\times,\{\ast\})$ with respect to the maps $U\phi_i$, which commutes.

In the third place, the coherence conditions (the pentagon for the associator, the triangle for the unit and the hexagons for the symmetry, together with $\beta_{\cE_2,\cE_1}\beta_{\cE_1,\cE_2}=\mathrm{id}$ for the symmetry $\beta$) are equalities between morphisms of $\Sk$, whose images by $U$ are the corresponding equalities in $(\mathsf{Set},\times,\{\ast\})$, which hold; since $U$ is faithful, $(\Sk,\times,\cI)$ is a symmetric monoidal category \cite[Chapters~VII and~XI]{MacLane}.

The grading is Proposition~\ref{prop:operations}(a) together with the preservation of the degree by the morphisms. For distributivity, the canonical bijection $Z\times(Z_1\sqcup Z_2)\to(Z\times Z_1)\sqcup(Z\times Z_2)$ commutes with the involutions and preserves the weights, so it is an isomorphism; its naturality follows, as before, from the fact that $U$ is faithful.
\end{proof}

\begin{remark}[$C^\ast$ and the Grothendieck group]\label{rem:Kzero}
The invariant $C^\ast=1/(1+\sqrt K)$ depends on the skeleton only through its degree; as a function of it, $C^\ast(K)$, it is constant on each $\Sk_K$ and, since every morphism preserves the degree, as a functor to the discrete category of the real numbers it sends every morphism to an identity. The degree is multiplicative and constant on isomorphism classes, so it induces a surjective homomorphism from the Grothendieck group \cite[Chapter~II]{Weibel2013} of the monoid of classes of non-empty skeletons onto $\mathbb R_{>0}$. It is not injective: $\cI$ and a free orbit of ratio $0$ and degree $1$ have the same degree, and their classes in the Grothendieck group are different, since the number of sites, which is multiplicative, induces a homomorphism to $(\mathbb Q_{>0},\times)$ that takes on them the values $1$ and $2$. The complete description of this group, and of the semiring of classes with its arithmetic, is given in \cite{PaperVIII}.
\end{remark}

\subsection{Classification}\label{subsec:classification}

\begin{theorem}[Classification]\label{thm:classification}
Two skeletons are isomorphic if and only if they have the same degree $K$, the same number $f$ of fixed points and the same multiset of ratios $\{t_O\}$ of their free orbits. Moreover, for every $K>0$, every $f\ge0$ and every finite multiset of $k$ non-negative real numbers there exists a skeleton with these data; for $f=k=0$ it is $\emptyset_K$.
\end{theorem}

\begin{proof}
An isomorphism preserves the degree, sends fixed points to fixed points and free orbits bijectively onto free orbits, and preserves the ratios by Proposition~\ref{prop:morphisms}. Conversely, given two skeletons with the same data, we choose a bijection between their fixed points and a bijection between their free orbits that preserves the ratios. On each pair of corresponding orbits $O\to O'$, we send the site with $\log r\ge0$ to the site with $\log r\ge0$ (either of the two, if $t_O=0$) and its partner to its partner; the resulting bijection commutes with the involutions and preserves $\log r$, hence also $\kappa=\sqrt K\,e^{-\log r}$ (Proposition~\ref{prop:param}). For the existence, we take $f$ fixed points of weight $\sqrt K$ and, for each $t$ of the multiset, a free orbit with weights $\sqrt K\,e^{\mp t}$.
\end{proof}

For example, the skeletons with one free orbit and no fixed points are parametrized by the pair $(K,t)\in\mathbb R_{>0}\times[0,\infty)$, and the skeletons of a given degree are not determined by their degree: there are infinitely many classes of degree $1$ besides $\cI$. Equivalently, the class of a skeleton is determined by its degree, its number of fixed points and the symmetric element $\Phi=\sum_zx^{\log r_z}$ of the group semiring $\mathbb N_0[\mathbb R]$ \cite{Golan1999}; this is the starting point of \cite{PaperVIII}, where the semiring of classes, its characters, its Grothendieck groups and its factorization theory are studied. In the language of $C_2$-sets over $\mathbb R$, the theorem is the decomposition of a finite equivariant set into orbits, of three types: fixed points over $0$, free orbits over $0$ (ratio $0$) and free orbits over $\{t,-t\}$ with $t>0$. The invariants are the number of points over each value and the number of fixed points, which, over each point of $\mathbb R/C_2$, are the marks $|X|$ and $|X^{C_2}|$ of the theory of Burnside rings \cite{Solomon1967,tomDieck1979}; see \cite[Section~6]{PaperVIII}.

\subsection{Products of complete structures and of spectral realizations}\label{subsec:products-complete}

We will see now that the product of skeletons extends to complete structures, while, for spectral realizations, the product depends on the spectral functions that are chosen and, with one of the natural choices, no longer satisfies (H1).

\begin{proposition}[Products of complete structures]\label{prop:product-complete}
Let $(\cE_1,A,B)$ and $(\cE_2,A',B')$ be complete SDS with $N$ and $N'$ modes. The amplitudes $A_{(j,j')}(z,w)=A_j(z)A'_{j'}(w)$ and $B_{(j,j')}(z,w)=B_j(z)B'_{j'}(w)$ satisfy \textup{(B1)} and \textup{(B2)} on $\cE_1\times\cE_2$, so the product of two complete SDS is a complete SDS. If the two structures carry spectral functions $h_j$ and $h'_{j'}$, the product carries the spectral functions $h_{(j,j')}=h_jh'_{j'}$, and then
\[
u^{(12)}_{(z,w)}=u_z\,u'_w,\qquad s^{(12)}_{(z,w)}=u_zu'_w+b_zb'_w,\qquad b=s-u,\ b'=s'-u'.
\]
If $h_j=g_{\lambda_j}$ and $h'_{j'}=g_{\lambda'_{j'}}$, the $NN'$ functions $h_{(j,j')}$ span, for non-empty factors, a space of dimension at most $N+N'-1$. In particular, they are linearly dependent as soon as $N\ge2$ and $N'\ge2$, and, if \textup{(H2)} holds on the product, its response rank satisfies $\rresp\le N+N'-1$.
\end{proposition}

\begin{proof}
(B1): the vectors $\bA(z)\otimes\bA'(w)$ are the Kronecker products of two linearly independent families, hence they are linearly independent \cite[Section~4.2]{HornJohnson1991}. (B2):
\[
B_{(j,j')}(z,w)=\kappa_1(z)A_j(\sigma_1z)\,\kappa_2(w)A'_{j'}(\sigma_2w)=(\kappa_1\otimes\kappa_2)(z,w)\,A_{(j,j')}(\sigma_1z,\sigma_2w).
\]
The formulas for $u^{(12)}$ and $s^{(12)}$ are obtained by expanding the sums. For $\lambda\neq\mu$ one has
\[
g_\lambda\,g_\mu=\frac{t^2}{(1-\lambda t)(1-\mu t)}=\frac{g_\lambda-g_\mu}{\lambda-\mu},
\]
and for $\lambda=\mu$ the product is $g_\lambda^2$. Thus, every $h_{(j,j')}$ is in the subspace spanned by the functions $g_\lambda$, $\lambda\in\{\lambda_j\}\cup\{\lambda'_{j'}\}$, and by the functions $g_\lambda^2$ for the common eigenvalues. If $\Lambda$ and $\Lambda'$ are the sets of eigenvalues of the two factors, these are $|\Lambda\cup\Lambda'|+|\Lambda\cap\Lambda'|=|\Lambda|+|\Lambda'|\le N+N'$ functions. In the expression of $g_\lambda g_\mu$ for $\lambda\neq\mu$, the coefficients of $g_\lambda$ and of $g_\mu$ add up to zero, and $g_\lambda^2$ has no component on the functions $g$. Thus, every $h_{(j,j')}$ is the image, by the map that sends a vector of coefficients to the corresponding combination of these functions, of a vector of the subspace in which the coefficients of the functions $g_\lambda$ add up to zero, which has dimension $|\Lambda|+|\Lambda'|-1\le N+N'-1$. The bound for $\rresp$ follows from Proposition~\ref{prop:withoutH1}.
\end{proof}

When the factors come from probabilistic models, the spectral functions $h_jh'_{j'}$ are those of two independent systems, each one reset by its own clock with the same parameter $\gamma$: $u^{(12)}=uu'$ is the probability that both exit through $0$ before their respective next resets, and $s^{(12)}=uu'+bb'$ the probability that both exit through the same end before them, so that $C^{(12)}$ is the probability that both exit through $0$ conditional on their exiting through the same end; the mixed outcomes do not enter. We use this reading only as a motivation. For this choice and spectral functions of resolvent type, (H1), the hypothesis of Theorem~\ref{thm:rankM}, is exactly what fails. It is not the only natural choice. For the synchronous product, with transition matrix $P\otimes P'$ and a single clock, the resolvent gives the spectral functions $g_{\lambda_j\lambda'_{j'}}$, which are linearly independent whenever the products $\lambda_j\lambda'_{j'}$ are distinct; in that case (H1) holds, and under (H2) Theorem~\ref{thm:rankM} gives $\rresp=\rank M$. This does not happen for the walks of Section~\ref{sec:ruin}: their spectrum is symmetric, $\lambda_{a-j}=-\lambda_j$, so that $\lambda_j\lambda'_{j'}=\lambda_{a-j}\lambda'_{a'-j'}$, and (H1) also fails for the synchronous product of two of these walks. Condition (H2) passes to the product when the channels $u$ and $b=s-u$ of the factors are positive, as happens in the biased random walks of Section~\ref{sec:ruin}, since $s^{(12)}=uu'+bb'$. For large factors, the number of free orbits of the product, $k_{12}=(m_1m_2-f_1f_2)/2$, grows like the product of the sizes, while the response rank grows at most like their sum.

\begin{example}[Response rank below the number of free orbits]\label{ex:9-12}
Let $\cE_1=\mathcal P_5(0.7)$ and $\cE_2=\mathcal P_5(0.3)$ be progression skeletons of degree $1$ with five sites \cite[Example~2.12]{PaperVIII}, with identity amplitudes (for any assignment of the modes to the sites) and spectral functions $g_{\lambda_j}$, where we choose $\lambda_j=0.1,0.2,0.3,0.4,0.5$ for the first factor and $\lambda'_j=-0.1,-0.2,-0.3,-0.4,-0.5$ for the second. These parameters are not the spectrum of a walk: any distinct values in $(-1,1)$ give a spectral realization, and the response rank of the product depends on the choice. Each factor is a spectral realization with $k=2$ and $\rresp=2$. The product, with the spectral functions $h_jh'_{j'}$, has $m=25$, $f=1$ and $k_{12}=12$, its amplitudes satisfy (B1) and (B2), and $\rank M_{12}=12$ by (B1), as in the last step of the proof of Theorem~\ref{thm:rankM}, which does not use (H1). The bound of Proposition~\ref{prop:product-complete} gives $\rresp\le9$, and it is attained. Let us put $y=e^{1/10}$. The weights of the product are integer powers of $y$, and each component of the response is a combination of the ten functions $g_\lambda$, so $\rresp$ is the rank of a $12\times10$ matrix of Laurent polynomials in $y$ with rational coefficients. An exact computation gives rank $9$ over $\mathbb Q(y)$, and since $y$ is transcendental, this is also the rank at $y=e^{1/10}$. Thus, $\rresp=9<12$. The characterization of neutrality also fails for the product. The $C^\ast$-level set is $\{\pi\in\Dbar:\langle\pi,v^{(12)}(\gamma)\rangle=0\ \text{for every }\gamma\}$, by linearity in $\pi$, so it has dimension $m-1-\rresp=15$, while $\dim\Sbar=f+k_{12}-1=12$. Since the level set contains the interior neutral distributions, it contains interior distributions that are not neutral, at which $C(\pi,\gamma)=C^\ast$ for every $\gamma$. For the product of the structures of two walks of the gambler's ruin model on $\{0,\dots,6\}$, with parameters $p$ and $p'$, an exact computation for $p,p'\in\{\frac12,\frac15,\frac45,\frac1{10},\frac9{10},\frac9{25},\frac{16}{25}\}$, values chosen so that all the quantities are in $\mathbb Q(\sqrt3)$, gives $\rresp=8$ when $pq\neq p'q'$, in which case the two spectra share only the eigenvalue $0$, and $\rresp=4$ when $pq=p'q'$, a case in which they coincide, which happens when the two walks are equal ($p'=p$) or one is the reflection of the other ($p'=q$).
\end{example}

The skeleton carries, therefore, the algebra of the class, and the complete structures follow it, but the analytic layer depends on the spectral functions of the product: for two independent copies of realizations of resolvent type with at least two modes each, the product is a complete SDS to which Theorems~\ref{thm:characterisation} and~\ref{thm:rankM} do not apply. Which structures on a product are realized by a process, and with which spectral functions, belongs to the question of realizability.


\section{Inside a skeleton}\label{sec:rigidity}

In this section we study the interior of a single skeleton $\cE=(Z,\sigma,\kappa)$ and we ask which of the usual constructions in vector spaces, groups or modules it admits (internal composition laws, quotients and symmetries); we will see that it admits all of them, but only in degenerate forms, determined by the data of Theorem~\ref{thm:classification}.

\subsection{Compatible operations}

\begin{theorem}[The weight obstructs internal operations]\label{thm:rigidity}
Let $\cE$ be a skeleton of degree $K$, and assume that on $Z$ there is defined an internal composition law $(z,w)\mapsto z\cdot w$ with which the weight is compatible, in the sense that
\begin{equation}
\sqrt K\,\kappa(z\cdot w)=\kappa(z)\,\kappa(w)\qquad\text{for all }z,w\in Z .
\label{eq:compatible}
\end{equation}
Then $\kappa\equiv\sqrt K$ and all the quotients are equal to $1$.
\end{theorem}

\begin{proof}
We define $\ell$ by $\kappa=\sqrt K\,e^{-\ell}$, so that condition \eqref{eq:compatible} says that $\ell(z\cdot w)=\ell(z)+\ell(w)$ for all $z,w$. Having fixed $z$, let $z_1=z$ and $z_{n+1}=z_n\cdot z$; one has $\ell(z_n)=n\,\ell(z)$ and, since the $z_n$ are in the finite set $Z$, there exist $n<n'$ with $z_n=z_{n'}$, from which $n\,\ell(z)=n'\,\ell(z)$ and, therefore, $\ell(z)=0$.
\end{proof}

The theorem uses neither the involution nor any relation between the operation and $\sigma$. The natural compatible structures are the groups in which $\sigma$ is the inversion, and for them there is an additional arithmetic obstruction, independent of the weight.

\begin{proposition}[Abelian group structures]\label{prop:groups}
Let $(Z,\sigma)$ be a non-empty finite set with an involution, $|Z|=m$, with $f$ fixed points. There exists an abelian group structure on $Z$ in which $\sigma(z)=-z$ if and only if $f=2^j$, where $j=0$ if $m$ is odd and $1\le j\le v_2(m)$ if $m$ is even, $v_2$ being the $2$-adic valuation.
\end{proposition}

\begin{proof}
The proof uses the classical description of the $2$-torsion of a finite abelian group \cite[Chapter~I]{Lang2002}. In such a structure, the fixed points of $\sigma$ are the elements with $2z=0$, which form the $2$-torsion subgroup; this is elementary abelian of rank $j$, equal to the number of cyclic factors of even order in the primary decomposition of the group. Since the $2$-primary part is $\bigoplus_{i=1}^j\mathbb Z/2^{a_i}$, with $a_i\ge1$ and $\sum a_i=v_2(m)$, one has $j\le v_2(m)$, $j\ge1$ when $m$ is even (by Cauchy's theorem) and $j=0$ when $m$ is odd. Conversely, given such a $j$, we choose $a_1,\dots,a_j\ge1$ with sum $v_2(m)$ and we take as $G$ the product of the corresponding cyclic $2$-groups with a cyclic group of order $m/2^{v_2(m)}$. In this case, $G$ has exactly $2^j=f$ elements with $g=-g$ and $(m-f)/2$ pairs $\{g,-g\}$, so that every bijection $Z\to G$ that sends the fixed points to $2$-torsion elements and the orbits to pairs transports the group structure, and with it $\sigma$ becomes the inversion.
\end{proof}

\begin{corollary}\label{cor:f0}
A skeleton with $f=0$ admits no group structure, abelian or not, in which $\sigma$ is the inversion, because the neutral element is fixed. For abelian groups, Proposition~\ref{prop:groups} gives: for $m=6$, the only possible value of $f$ is $2$, realized by $\mathbb Z/6$; for $m=4$, the possible values are $2$ and $4$; for $m=12$, they are $2$ and $4$. In particular, $m=12$, $f=6$ is impossible for abelian groups.
\end{corollary}

In non-abelian groups the inversion is still an involution, but its number of fixed points, which is the number of elements of order at most $2$, is no longer restricted to the powers of $2$; for example, the dihedral group of order $10$ has $f=6$. In any case, Theorem~\ref{thm:rigidity} applies: whatever the chosen group, a compatible weight is constant. On the other hand, the arithmetic of Proposition~\ref{prop:groups} is not seen in the classification, which records the number $f$ but not its arithmetic.

\subsection{Congruences and quotients}

\begin{definition}[Congruence]
A \emph{congruence} on a skeleton $\cE$ is an equivalence relation $\sim$ on $Z$ such that $z\sim w$ implies $\sigma z\sim\sigma w$ and $\kappa(z)=\kappa(w)$.
\end{definition}

\begin{proposition}[Quotients]\label{prop:quotients}
\leavevmode
\begin{enumerate}[label=\textup{(\alph*)}]
\item If $\sim$ is a congruence, then $Z/{\sim}$, with the induced $\bar\sigma$ and $\bar\kappa$, is a skeleton of the same degree, and the projection is a surjective morphism.
\item Every surjective morphism of skeletons $\phi:\cE\to\cE'$, with $\cE'=(Z',\sigma',\kappa')$, factors as the projection onto $\cE/{\ker\phi}$ followed by an isomorphism, where $z\ker\phi\,w$ if and only if $\phi(z)=\phi(w)$.
\item There is a maximal congruence: $z\equiv_\kappa w$ if and only if $\kappa(z)=\kappa(w)$. The quotient $\cE/{\equiv_\kappa}$ is isomorphic to the \emph{reduced skeleton} on the set of values of the weight, which we denote by $V=\kappa(Z)\subset\mathbb R_{>0}$, with involution $v\mapsto K/v$ and weight the identity.
\end{enumerate}
\end{proposition}

\begin{proof}
(a) $\bar\sigma$ and $\bar\kappa$ are well defined by the two conditions, $\bar\sigma^2=\mathrm{id}$, $\bar\kappa>0$, and $\bar\kappa([z])\bar\kappa(\bar\sigma[z])=\kappa(z)\kappa(\sigma z)=K$. The projection commutes with the involutions and preserves the weights by construction. (b) This is the analogue, in our setting, of the first isomorphism theorem of universal algebra \cite[Chapter~II]{BurrisSankappanavar1981}. $\ker\phi$ is a congruence because $\phi$ commutes with $\sigma$ and preserves $\kappa$. The induced map $Z/{\ker\phi}\to Z'$ is a bijective morphism, hence an isomorphism. (c) $\equiv_\kappa$ is a congruence, because $\kappa(z)=\kappa(w)$ implies $\kappa(\sigma z)=K/\kappa(z)=K/\kappa(w)=\kappa(\sigma w)$, and every congruence is contained in it by definition. The map $[z]\mapsto\kappa(z)$ identifies the quotient with $V$, and $\bar\sigma$ becomes $v\mapsto K/v$.
\end{proof}

A congruence can only identify the two sites of a free orbit when its ratio is $0$, and then the orbit becomes a fixed point of the quotient (Proposition~\ref{prop:morphisms}). The congruences of $\cE$ are the equivalence relations that refine $\equiv_\kappa$ and are compatible with $\sigma$: on each pair of level sets $\{\kappa=v\}\cup\{\kappa=K/v\}$ with $v\ne\sqrt K$ they are the $\sigma$-equivariant partitions, and on $\{\kappa=\sqrt K\}$ the $\sigma$-stable ones. Since $\kappa$ is generically injective on the sites of the free orbits, a generic skeleton with few fixed points has few congruences.

\subsection{Automorphisms}

\begin{proposition}[Automorphism group]\label{prop:aut}
Let $\cE$ be a skeleton with $f$ fixed points, $n_0$ free orbits of ratio $0$ and, for each $t>0$, $n_t$ free orbits of ratio $t$. Then
\[
\Aut(\cE)\cong S_f\times\bigl(S_2\wr S_{n_0}\bigr)\times\prod_{t>0}S_{n_t},
\qquad
|\Aut(\cE)|=f!\;2^{n_0}n_0!\prod_{t>0}n_t! .
\]
In particular, $\Aut(\cE)$ is trivial if and only if $f\le1$, $n_0=0$ and the ratios of the free orbits are pairwise distinct; for $f\le1$, this is the generic situation.
\end{proposition}

\begin{proof}
An automorphism commutes with $\sigma$, so it sends fixed points to fixed points and free orbits to free orbits, and, by Proposition~\ref{prop:morphisms}, it sends an orbit to an orbit of the same ratio. When the ratio is positive, the two sites carry different weights, and once the image orbit is chosen, the image of each site is forced. When the ratio is $0$, $\kappa$ is constant on the orbit and the two sites can be exchanged, which gives the factor $2$ for each of these orbits and, together with the permutations of these orbits, the wreath product $S_2\wr S_{n_0}$ \cite[Chapter~4]{JamesKerber1981}. Conversely, every such choice defines an automorphism.
\end{proof}

The three results say the same thing: the weight is the obstruction to internal operations (Theorem~\ref{thm:rigidity}), to the identification of sites (Proposition~\ref{prop:quotients}) and to symmetry (Proposition~\ref{prop:aut}), and in each case the answer is computed from the data of the classification $(K,f,\{t_O\})$, without any new invariant appearing. Since the skeletons are classified in this same article, the programme of subobjects, quotients, dependence and generation, so fruitful for vector spaces, is soon exhausted, and the interest lies in the class, where the product decomposes the orbits and the resulting arithmetic is not trivial \cite{PaperVIII}.


\section{The geometry of the separatrix}\label{sec:geometry}

We now study the geometry of the separatrix, which carries at the same time two geometries of the simplex. On the one hand, the open simplex $\Delta$ carries the Fisher--Rao metric, for which the map $\pi\mapsto2\sqrt\pi$ is an isometry onto an open subset of the sphere of radius $2$ \cite{AmariNagaoka,AyJostLeSchwachhofer2017}, a picture already used for reset distributions in \cite{PaperV}, and the Fisher--Rao metrics are, up to a common constant factor, the only family of Riemannian metrics on the simplices that is invariant under congruent Markov morphisms \cite{Cencov1982}, see \cite{AyJostLeSchwachhofer2017} for a modern statement; on the other hand, it carries the Aitchison structure of compositional data analysis \cite{Aitchison1982,PawlowskyEgozcue2001,Egozcue2003}, which is a structure of real vector space with sum $(\pi\oplus\rho)_z=\pi_z\rho_z/\sum_w\pi_w\rho_w$, product by scalars $(\lambda\odot\pi)_z=\pi_z^\lambda/\sum_w\pi_w^\lambda$ and difference $\pi\ominus\rho=\pi\oplus((-1)\odot\rho)$, that is, $(\pi\ominus\rho)_z=(\pi_z/\rho_z)/\sum_w(\pi_w/\rho_w)$.

\begin{proposition}[Two geometries of the separatrix]\label{prop:geometry}
Let $\cE$ be a non-empty skeleton and $\Sigma=\Sbar\cap\Delta$. Then:
\begin{enumerate}[label=\textup{(\alph*)}]
\item In the coordinates $x=\sqrt\pi$, $\Sigma$ is the intersection of the positive part of the unit sphere with the linear subspace $L=\{x:\ x_z=r_z^{1/2}x_{\sigma z}\text{ for every }z\}$, of dimension $f+k$, and therefore $\Sigma$ is totally geodesic for the Fisher--Rao metric, of dimension $f+k-1$ and codimension $k$, and for every $\pi\in\Delta$
\[
d_{FR}(\pi,\Sigma)=2\arccos\bigl\|P_L\sqrt\pi\bigr\|,
\]
where $P_L$ is the orthogonal projection onto $L$.
\item In the Aitchison structure, $\Sigma=\pi^\ast\oplus H$ for every $\pi^\ast\in\Sigma$, where $H=\{\rho\in\Delta:\rho_z=\rho_{\sigma z}\text{ for every }z\}$ is the linear subspace of the $\sigma$-symmetric distributions, and one may take $\pi^\ast\propto\kappa^{-1/2}$. Thus $\Sigma$ is an affine subspace, and $\Delta/H$ has dimension $k$.
\end{enumerate}
\end{proposition}

\begin{proof}
(a) On the open simplex, neutrality $\pi_z/\pi_{\sigma z}=r_z$ is written $x_z=r_z^{1/2}x_{\sigma z}$, which is the equation of $L$ and leaves one free coordinate for each orbit. Since the intersection of the sphere with a linear subspace is a great subsphere, $\Sigma$ is totally geodesic. On the other hand, the Fisher--Rao distance is twice the spherical angle, and the angle from a unit vector to a great subsphere is $\arccos\|P_L\sqrt\pi\|$; it remains to see that the nearest point lies in $\Sigma$, and this is because each coordinate of $P_L\sqrt\pi$ is a positive combination of coordinates of $\sqrt\pi$ on an orbit, so that the projection of a vector with positive coordinates has positive coordinates too. (b) If $\pi\in\Sigma$, the distribution $\rho=\pi\ominus\pi^\ast$ satisfies $\rho_z/\rho_{\sigma z}=(\pi_z/\pi_{\sigma z})/(\pi^\ast_z/\pi^\ast_{\sigma z})=1$, that is, $\rho\in H$, and conversely $\pi^\ast\oplus\rho$ is neutral for every $\rho\in H$. Finally, for $\pi^\ast\propto\kappa^{-1/2}$ we have $\pi^\ast_z/\pi^\ast_{\sigma z}=(\kappa(\sigma z)/\kappa(z))^{1/2}=r_z$, so that $\pi^\ast\in\Sigma$.
\end{proof}

Part (b) is a case of a general fact: since $\Sigma$ is defined by affine conditions on $\log\pi$, it is a log-linear family, flat for the exponential connection of information geometry \cite{AmariNagaoka}, whose affine structure on the open simplex is the Aitchison one. Part (a), on the contrary, is less expected, because the two geometries are of a different nature: the Aitchison geometry is flat and comes from a Euclidean norm, whereas the Fisher--Rao geometry is curved and bounded; that the separatrix is straight in both is, therefore, a rigidity property of the structure. The distribution $\pi^\ast\propto\kappa^{-1/2}$ is the canonical neutral distribution of \cite[Proposition~6.3]{PaperVIII}. In the gambler's ruin, part (b) says that the neutral reset distributions are the profiles symmetric with respect to the midpoint, shifted, in the Aitchison sense, by the profile $\pi^\ast_z\propto(p/q)^{z/2}$, and, for a spectral realization, the dimension $k$ of $\Delta/H$ is the response rank, so that moving the quotients $r_z$ translates the separatrix in the Aitchison sense without changing its direction $H$. Let us see, finally, that this geometry is compatible with the operations of Section~\ref{sec:category}.

\begin{proposition}[Morphisms and products]\label{prop:geometry-ops}
\leavevmode
\begin{enumerate}[label=\textup{(\alph*)}]
\item If $\phi:\cE_1\to\cE_2$ is a morphism of skeletons, the push-forward $(\phi_\#\pi)_{z'}=\sum_{\phi(z)=z'}\pi_z$ maps $\Sbar_1$ into $\Sbar_2$, and, if $\phi$ is surjective, it maps $\Sigma_1$ into $\Sigma_2$.
\item If $\pi_i\in\Sbar_i$, then $\pi_1\otimes\pi_2\in\Sbar_{12}$, the separatrix of $\cE_1\times\cE_2$, where $(\pi_1\otimes\pi_2)_{(z,w)}=\pi_{1,z}\pi_{2,w}$.
\end{enumerate}
\end{proposition}

\begin{proof}
(a) Let $z'\in Z_2$. Since $\phi$ commutes with the involutions, $\phi(z)=z'$ if and only if $\phi(\sigma_1z)=\sigma_2z'$, and, since it preserves the weights, $\kappa_1(z)=\kappa_2(z')$ for these $z$; using the linear form of neutrality we obtain
\[
\sqrt K\,(\phi_\#\pi)_{\sigma_2z'}=\sum_{\phi(z)=z'}\sqrt K\,\pi_{\sigma_1z}=\sum_{\phi(z)=z'}\kappa_1(z)\pi_z=\kappa_2(z')\,(\phi_\#\pi)_{z'} .
\]
If moreover $\phi$ is surjective, each coordinate $(\phi_\#\pi)_{z'}$ is the sum of the $\pi_z$ over the fibre $\phi^{-1}(z')$, which is not empty, and, if $\pi\in\Sigma_1$, all these $\pi_z$ are positive, hence $(\phi_\#\pi)_{z'}>0$ for every $z'$ and $\phi_\#\pi\in\Sigma_2$. (b) If $\pi_i\in\Sbar_i$, that is, $\sqrt{K_i}\,\pi_{i,\sigma_iz}=\kappa_i(z)\pi_{i,z}$, multiplying the two equalities we obtain
\[
\sqrt{K_1K_2}\,\pi_{1,\sigma_1z}\pi_{2,\sigma_2w}=\kappa_1(z)\pi_{1,z}\,\kappa_2(w)\pi_{2,w},
\]
which is the neutrality condition of $\pi_1\otimes\pi_2$ in $\cE_1\times\cE_2$, of degree $K_1K_2$ and weight $\kappa_1\otimes\kappa_2$.
\end{proof}

The image of the tensor map is, in general, a proper subset of the separatrix of the product: by Proposition~\ref{prop:operations}(b), $\Sbar_{12}$ has dimension $(m_1m_2+f_1f_2)/2-1$, and, for non-empty factors, the image has codimension $\tfrac12[(m_1-1)(m_2-1)+(f_1-1)(f_2-1)]$ in it, which vanishes only when one of the factors is a one-point skeleton or the factors are a single free orbit and a set of fixed points \cite[Proposition~6.4]{PaperVIII}. Therefore the neutral distributions of a product can correlate the two factors, which reflects the splitting of the orbits.

\section{What the structure does not determine: orientation}\label{sec:orientation}

In the previous sections we have seen that the axioms fix the invariant value $C^\ast$, the separatrix and, for a spectral realization, the response rank; in this one we study whether they also fix the \emph{orientation} of the response, that is, the sign of $\partial_\gamma C(\pi,\gamma)$ for $\pi\notin\Sbar$. In the first version of \cite{PaperIII} a positive answer was conjectured, in a specific form, which was withdrawn in the revised version: the conjecture stated that this sign is that of $\langle\pi-\pi^\ast,\psi(\gamma)\rangle$, with $\psi$ the differential of the response at the separatrix (Section~\ref{sec:rank}), so that every distribution lying on one side of the separatrix would respond monotonically to resetting, with a sign determined by the side. We call this sign the \emph{geometric criterion} and the sign of $\partial_\gamma C$ the \emph{analytic criterion}, and we determine exactly when they agree in the two-site case, for arbitrary weights, amplitudes and spectral functions.

Let us consider the two-site case: $Z=\{1,2\}$, $\sigma=(1\,2)$ and $\kappa=(\kappa_1,\kappa_2)$ with $\kappa_1\kappa_2=K$, so that $(k,f)=(1,0)$, $r:=r_1=(\kappa_2/\kappa_1)^{1/2}$ and $\Sbar=\{\pi^\ast\}$, with $\pi^\ast=(r,1)/(1+r)$; we take amplitudes satisfying (B1) and (B2) and differentiable spectral functions with (H2), and we assume $u_1,u_2>0$. We write the distributions as $\pi=(\alpha,1-\alpha)$, so that $\pi^\ast$ corresponds to $\alpha^\ast=r/(1+r)$, and we define
\[
\rho(\gamma)=r\,\frac{u_1(\gamma)}{u_2(\gamma)} .
\]
We shall refer to all this as \emph{the two-site case}.

\begin{proposition}[The two criteria for two sites]\label{prop:orient}
In the two-site case, for every distribution $\pi=(\alpha,1-\alpha)$ and every $\gamma\in(0,1)$, we have
\[
\operatorname{sgn}\partial_\gamma C(\pi,\gamma)=\operatorname{sgn}(\alpha-\alpha^\ast)\,\operatorname{sgn}\rho'(\gamma),
\qquad
\operatorname{sgn}\langle\pi-\pi^\ast,\psi(\gamma)\rangle=\operatorname{sgn}(\alpha-\alpha^\ast)\,\operatorname{sgn}\bigl(\rho(\gamma)-1\bigr).
\]
\end{proposition}

\begin{proof}
With $R=u_1/u_2$ and $s_1=u_1+\kappa_1u_2$, $s_2=u_2+\kappa_2u_1$, we have
\[
C=\frac{\alpha R+1-\alpha}{(\alpha+(1-\alpha)\kappa_2)R+\alpha\kappa_1+1-\alpha},
\qquad
\frac{dC}{dR}=\frac{\alpha^2\kappa_1-(1-\alpha)^2\kappa_2}{\bigl((\alpha+(1-\alpha)\kappa_2)R+\alpha\kappa_1+1-\alpha\bigr)^2}.
\]
The numerator has the sign of $\alpha\sqrt{\kappa_1}-(1-\alpha)\sqrt{\kappa_2}$, that is, of $\alpha-\alpha^\ast$; and $\partial_\gamma C=(dC/dR)R'$ with $\operatorname{sgn}R'=\operatorname{sgn}\rho'$. For the second identity, $\psi$ is a positive multiple of $v$, with $v_1=\sqrt K\,u_1-\kappa_1u_2=\kappa_1(\rho-1)u_2$ (since $\sqrt K/\kappa_1=r$) and $v_2=-r\,v_1$ by Lemma~\ref{lem:antisymmetry}. Since $\pi-\pi^\ast=(\alpha-\alpha^\ast)(1,-1)$, we obtain $\langle\pi-\pi^\ast,v\rangle=(\alpha-\alpha^\ast)(1+r)v_1$, which has the sign of $(\alpha-\alpha^\ast)(\rho-1)$.
\end{proof}

\begin{theorem}[Coincidence criterion]\label{thm:orient}
In the two-site case, and for a given $\gamma$, the analytic and the geometric criteria give the same sign for every non-neutral distribution $\pi$ if and only if $\operatorname{sgn}\rho'(\gamma)=\operatorname{sgn}(\rho(\gamma)-1)$. In other words, at the points where $\rho\ne1$ and $\rho'\ne0$, the two criteria agree when $\rho$ is moving away from $1$ and disagree when it is moving towards $1$; at a point with $\rho=1$, the geometric criterion gives $0$, so that they agree only if also $\rho'=0$.
\end{theorem}

\begin{proof}
Immediate from Proposition~\ref{prop:orient}, since the factor $\operatorname{sgn}(\alpha-\alpha^\ast)$ is common to both and non-zero outside $\Sbar$.
\end{proof}

For $\kappa\equiv1$ and $A=I_2$ we have $\rho=h_1/h_2$, and the theorem reduces to the criterion of \cite[Theorem~6.2]{PaperVII}; the general form was checked in exact rational arithmetic on $900$ random cases (random weights, amplitudes, spectral functions and points).

\begin{corollary}[Orientation is not determined by any of the layers separately]\label{cor:orient}
\leavevmode
\begin{enumerate}[label=\textup{(\alph*)}]
\item The conjecture is false. With $\kappa\equiv1$ and $A=I_2$ we have $\rho=h_1/h_2$, and, by Theorem~\ref{thm:orient}, every pair $h_1,h_2$ such that $h_1/h_2$ is increasing and less than $1$ on an interval, or decreasing and greater than $1$, is a counterexample on that interval, because there $\rho$ moves towards $1$. This is the case of $(h_1,h_2)=(1+\gamma,2)$, $(2+\gamma,3)$, $(1+2\gamma,3)$ and $(1+\gamma^2,2)$, for which the two criteria give opposite signs on the whole of $(0,1)$. On the other hand, for $(h_1,h_2)=(e^\gamma,2)$, the quotient $\rho=e^\gamma/2$ is increasing and equals $1$ at $\gamma=\log2$, so that the criteria disagree for $\gamma<\log2$ and agree for $\gamma>\log2$.
\item The skeleton and the amplitudes do not determine the orientation: the spectral families $(1+\gamma,2)$ and $(2,1+\gamma)$ share $\cE$, $A$ and $B$, but, since their quotients $\rho$ are inverse to each other, they give opposite signs of $\partial_\gamma C$ for every non-neutral $\pi$.
\item The skeleton and the spectral functions do not determine it either, not even when the spectral functions are of resolvent type. Let us take $\kappa\equiv1$ and $h_j=g_{\lambda_j}$ with $\lambda=(\tfrac12,-\tfrac12)$, and compare two choices of the amplitudes: with $A=I_2$, the criteria disagree for every $\gamma\in(0,1)$, whereas with the amplitudes of the gambler's ruin on $\{0,1,2,3\}$ with $p=\tfrac12$, which has precisely this skeleton and these spectral functions, they agree for every $\gamma\in(0,1)$, and the signs of $\partial_\gamma C$ given by the two choices are opposite.
\end{enumerate}
\end{corollary}

\begin{proof}
(a) and (b) follow from Theorem~\ref{thm:orient} with $\rho=h_1/h_2$. (c) We distinguish the two choices of the amplitudes.

\emph{Identity amplitudes.} With $A=I_2$, $\rho=g_{1/2}/g_{-1/2}=(1+t/2)/(1-t/2)$, which is greater than $1$ and increasing in $t$, hence decreasing in $\gamma$; therefore $\rho$ moves towards $1$ and the criteria disagree.

\emph{The gambler's ruin.} With $a=3$ and $p=\tfrac12$ we have $P=\begin{pmatrix}0&1/2\\1/2&0\end{pmatrix}$ and $e^{(0)}=(\tfrac12,0)$, so that
\[
u=t(I-tP)^{-1}e^{(0)}=\frac{t}{1-t^2/4}\Bigl(\frac12,\frac t4\Bigr),
\qquad
\rho=\frac{u_1}{u_2}=\frac2t>2 ,
\]
which is increasing in $\gamma$; therefore $\rho$ moves away from $1$ and the criteria agree. It remains to check that this chain has the skeleton and the spectral functions of the statement: the eigenvalues of $P$ are $\pm\tfrac12$, so that, by \eqref{eq:ruinspec}, the spectral functions are $g_{\pm1/2}$; explicitly, $u_1=\tfrac14(g_{1/2}+g_{-1/2})$ and $u_2=\tfrac14(g_{1/2}-g_{-1/2})$, so the amplitudes are $\bA(1)=(\tfrac14,\tfrac14)$ and $\bA(2)=(\tfrac14,-\tfrac14)$, which are linearly independent; and $\kappa(z)=(p/q)^{3-z}=1$.
\end{proof}

\begin{remark}[Attribution and reading]\label{rem:orient}
The orientation conjecture of the first version of \cite{PaperIII} is false, as was first observed by T.~Newton \cite{Newton}, whose counterexample is the first pair of Corollary~\ref{cor:orient}(a); the coincidence criterion was obtained afterwards, independently. It is worth making precise what fails: the two-site theorem of \cite{PaperIII}, which gives the sign of $\partial_\gamma C$ as $\operatorname{sgn}(\alpha-\alpha^\ast)\operatorname{sgn}R'$, is correct and agrees with Proposition~\ref{prop:orient}; the only thing that fails is the identification of that sign with the geometric one.

In summary, the axioms determine the static data of the response, that is, the value $C^\ast$, the position of the separatrix and the dimension of the response, but not its orientation, which depends both on the amplitudes and on the spectral functions, through the function $\rho$; Corollary~\ref{cor:orient} shows that it is determined neither by the triple $(\cE,A,B)$ nor by the pair $(\cE,h)$. On the other hand, in the physical realization of part (c), the gambler's ruin with $a=3$ and $p=\tfrac12$, the conjectured orientation does hold, so that knowing when it holds is a question about the concrete realizations, not about the structure. For random walks and birth--death chains, and in the continuum limit for diffusions with drift, the direction of the response of the exit probabilities to the resetting rate is studied, through stochastic orders of the exit pair, in \cite{NewtonVegaA}; a criterion, in terms of the mean and the coefficient of variation of the conditional completion times, for whether resetting favours a given outcome is given in \cite{PalEtAl2025}, and laws whose ordering does not depend on the restart are studied in \cite{Vidmar2022}.
\end{remark}

\section{Conclusions}\label{sec:conclusions}

We have seen that the invariance under resetting of the ruin probability from the midpoint, which was the starting point of this programme, is not an isolated property of the gambler's ruin, but a consequence of a spectral duality structure that has two levels. The first one is the skeleton, a finite set with an involution and a positive weight whose product on each orbit is constant, and in it reside the invariant $C^\ast$, the separatrix and the whole algebra of the class; the second one is the spectral level, formed by amplitudes linked by a duality whose weight does not depend on the mode and by spectral functions, and it is the one that carries the analytic content.

The mechanism of insensitivity is the duality, which balances each cycle of sites at a level fixed by the geometric mean of the weight on it (Theorem~\ref{thm:master}); when there is an involution and the product on the orbits is constant, all the orbits share that level, which is precisely $C^\ast=1/(1+\sqrt K)$, and, for a spectral realization, the insensitive distributions are exactly those of the separatrix (Theorem~\ref{thm:characterisation}). Around the separatrix, the dimension of the response is the rank of an explicit matrix, which for a spectral realization is the number of free orbits (Theorem~\ref{thm:rankM}). On the other hand, once reduced to the independent ones, each of the axioms has a well identified role (Section~\ref{sec:axioms}): the constant product makes the levels coincide, the involution makes the response correspond to the moduli of the weight, positivity places the levels in $(0,1)$, the full rank condition, which has two layers, implies finiteness, and the duality turns neutrality into a structural property.

As for the class, the skeletons, once the empty skeleton is admitted, form a symmetric monoidal category graded by the degree, which has in each degree finite colimits, pullbacks, equalizers and binary products, and in which the objects are classified by the degree, the number of fixed points and the ratios of the orbits (Section~\ref{sec:category}). On the contrary, seen from inside, a single skeleton is rigid (Section~\ref{sec:rigidity}), and its separatrix is straight both for the Fisher--Rao metric and for the Aitchison structure (Section~\ref{sec:geometry}). The passage to the spectral level is not automatic, however: the product of complete structures is complete, but the product of two independent copies of realizations of resolvent type is not, in general, a spectral realization, and its response rank can be smaller than its number of free orbits (Example~\ref{ex:9-12}); moreover, the orientation of the response is not determined by any of the layers separately (Corollary~\ref{cor:orient}).

This work leaves open three lines of research. The first one is the arithmetic of the class, which we study in \cite{PaperVIII}. The second one is \emph{realizability}, that is, the question of which concrete objects, inside and outside probability, carry a spectral duality structure (for one-dimensional diffusions, see \cite{NewtonVegaB1}), and what the general results of this paper say about them, without further computation; to this question belong the last two observations of the previous paragraph, because products are complete, but whether they are realizations depends on the spectral functions that are chosen, and the orientation depends on the realization. The third one gathers the questions left open by the axiomatic analysis:
\begin{itemize}[nosep]
\item to describe the exact role of full rank in terms of the amplitudes: under (A2)--(A4), (B2) and (H1), Lemma~\ref{lem:reduction} shows that the condition needed to exclude other levels is $TL_c\pi\ne0$ for every $\pi\in\Dbar$ and every $c\ne C^\ast$;
\item the case $N=m$, $\rank A\le m-2$, of the genericity question of Remark~\ref{rem:structural};
\item a criterion for the orientation with more than two sites;
\item the extension of the algebra to weighted permutations, in which, by Theorem~\ref{thm:perm}, the mechanism survives;
\item and \emph{projective morphisms}, maps with $\kappa_1=\lambda\,\kappa_2\circ\phi$ for a constant $\lambda>0$, which preserve the quotients and relate the degrees by $K_1=\lambda^2K_2$, so that the strata $\Sk_K$ become the fibres of a category over $\mathbb R_{>0}$ \cite[Section~10]{PaperVI}.
\end{itemize}

\section*{Acknowledgements}

The author thanks Tony Newton for stimulating discussions throughout the development of this research programme, and in particular for the counterexample discussed in Section~\ref{sec:orientation}. He is also grateful to several colleagues whose comments on this and related work helped to improve it.

\section*{Use of AI tools}

The author used AI tools (Claude, Anthropic) in every phase of the research: in the initial exploration, in the numerical and formal verification of the results (writing the code for the computations and for the Lean verification), in the editing of the Spanish text and in the writing of the English text. The direction of the research and the mathematical content are the author's, who takes full responsibility for them.

The main results have been verified in the proof assistant Lean~4 \cite{Lean4}, with the Mathlib library \cite{Mathlib}. The code was compiled with Lean~4 (version \texttt{v4.36.0-rc1}) and Mathlib (tag \texttt{v4.36.0-rc1}, revision \texttt{625d891}); it is available at Zenodo, doi:\allowbreak\href{https://doi.org/10.5281/zenodo.24754499}{10.5281/\allowbreak zenodo.24754499}. The following are verified:
\begin{itemize}[nosep]
\item in Section~\ref{sec:ruin}, the parity of the eigenvectors, the duality of the amplitudes for every mode, the constant product $K$, the value of the coupling constant at a neutral distribution and the classical value at the midpoint; Remark~\ref{rem:ruinskeleton};
\item Propositions~\ref{prop:param} and~\ref{prop:complete}, Lemmas~\ref{lem:Cstar} and~\ref{lem:reduction}, the structure theorem (Theorem~\ref{thm:master}), and the characterization of neutrality (Theorem~\ref{thm:characterisation});
\item Lemma~\ref{lem:antisymmetry}, Theorem~\ref{thm:rankM}, Proposition~\ref{prop:withoutH1}, Theorem~\ref{thm:levelset} and Example~\ref{ex:B1};
\item the independence of the axioms (Theorem~\ref{thm:independence}) with Countermodels~\ref{cm:A1}--\ref{cm:B2}, the last two for every $m\ge2$, Corollary~\ref{cor:A4}, Propositions~\ref{prop:A3} and~\ref{prop:permweights}, Theorem~\ref{thm:perm}, the characterization of neutrality in the example with two fixed points of Section~\ref{subsec:B1}, Corollary~\ref{cor:A2} and the first part of Proposition~\ref{prop:cheap};
\item Propositions~\ref{prop:operations}, \ref{prop:morphisms} and~\ref{prop:limits}, the symmetric monoidal structure with its coherence, grading and distributivity (Theorem~\ref{thm:monoidal}), the statements of Remark~\ref{rem:Kzero} on the degree and on the number of sites, the classification (Theorem~\ref{thm:classification}) and Proposition~\ref{prop:product-complete};
\item Theorem~\ref{thm:rigidity}, Proposition~\ref{prop:groups}, Corollary~\ref{cor:f0}, Proposition~\ref{prop:quotients} and the criterion for a trivial automorphism group in Proposition~\ref{prop:aut};
\item Proposition~\ref{prop:geometry}(b); in Proposition~\ref{prop:geometry}(a), the description of $\Sigma$ by $L$, its dimension, and the positivity of the projection $P_L$; Proposition~\ref{prop:geometry-ops} and, in logarithmic coordinates, the codimension of the image of the tensor map, together with the cases in which it vanishes;
\item Proposition~\ref{prop:orient}, Theorem~\ref{thm:orient} and Corollary~\ref{cor:orient}.
\end{itemize}
The following have not been formalized: in Section~\ref{sec:ruin}, the eigenvalues and eigenvectors of $S$, the spectral representation of the channels and the renewal formula, which are classical; the second part of Proposition~\ref{prop:cheap}; the description of the kernel of $TL_c$ in the example with two fixed points of Section~\ref{subsec:B1}; Proposition~\ref{prop:isolated}; Example~\ref{ex:9-12}, whose ranks are computed exactly with FLINT and GiNaC; the Riemannian statements of Proposition~\ref{prop:geometry}(a), that $\Sigma$ is totally geodesic and the distance formula; the description of the automorphism group and its order in Proposition~\ref{prop:aut}; and the numerical examples in the remarks.

The examples, and the statements that have not been formalized, were also tested, on instances, by programs in C++, in exact rational or quadratic arithmetic with GiNaC \cite{GiNaC} (version~1.8.10, on CLN~1.3.7) and FLINT \cite{FLINT} (version~3.6.0), through the author's library Herramientas (version~0.41.0). The following were tested in double precision: the statements on the Fisher--Rao metric, the spectral representation of Section~\ref{sec:ruin} for $a=7,10,12$ and the pair $(e^\gamma,2)$ of Corollary~\ref{cor:orient}(a). The programs are available together with the Lean code.

Lean checks the statements as they are written in the code. The correspondence between these formal statements and those of the paper has been checked by the author.

\section*{Declarations}

\noindent\textbf{Funding.} No funding was received for conducting this study.

\noindent\textbf{Conflicts of interest/Competing interests.} The author has no relevant financial or non-financial interests to disclose.

\noindent\textbf{Availability of data and material.} Not applicable: no data were generated or analysed in this study.

\noindent\textbf{Code availability.} The Lean~4 code and the C++ programs described in the section on the use of AI tools are available at Zenodo, doi:\allowbreak\href{https://doi.org/10.5281/zenodo.24754499}{10.5281/\allowbreak zenodo.24754499}.

\noindent\textbf{Authors' contributions.} Not applicable (single author).

\noindent\textbf{Ethics approval, consent to participate, consent for publication.} Not applicable.

\appendix
\section{Proof of Proposition~\ref{prop:isolated}}\label{app:isolated}

The idea of the proof is the following: the insensitivity of a distribution reduces, thanks to (H1), to a linear condition that depends on the level, and it is enough to check that, for almost every $D$, this condition holds only at the level $1/(1+\beta)$ and only for $\pi$ itself. For this we separate the levels into three cases and, in each one, we bound the dimension of the set of exceptional $D$.

We also denote by $A$ and $D$ the $N\times m$ matrices with columns $\bA(z)$ and $D(z)$, so that $\mathcal D=\{D:D\pi=0\}$ is a linear space of dimension $N(m-1)$. The argument with (H1) in the proof of Lemma~\ref{lem:reduction} does not need (B2), and it gives us, by (H1), that $\pi'\in\Dbar$ is insensitive at level $c$ for $(A,B)$ if and only if $((1-c)A-cB)\pi'=0$; since $B=\beta A+D$, this is written
\begin{equation}
\bigl(tA-cD\bigr)\pi'=0,\qquad t:=1-c(1+\beta),
\label{eq:pencil}
\end{equation}
where $t$ is a scalar, and not the variable $1-\gamma$. Let $b=A\pi$; since $A>0$ and $\pi>0$, all the entries of $b$ are positive and, for the same reason, $A\pi'\ne0$ for every $\pi'\in\Dbar$.

\emph{Level $c=0$.} In this case, \eqref{eq:pencil} reduces to $A\pi'=0$, which is impossible, so that this level never admits insensitive distributions.

\emph{Level $c=c_0:=1/(1+\beta)$.} Here $t=0$, and \eqref{eq:pencil} reduces to $D\pi'=0$. The $D\in\mathcal D$ with $\rank D<m-1$ form a proper algebraic subset of $\mathcal D$, since $\mathcal D$ contains matrices of rank $m-1$; for instance $D=EP$, where $P$ is a projection of $\mathbb R^Z$ with kernel $\mathbb R\pi$ and $E$ is injective on the image of $P$, which is possible because $N\ge m-1$. For every $D$ outside this subset, the kernel of $D$ is exactly $\mathbb R\pi$, and the only distribution it contains is $\pi'=\pi$.

\emph{Levels $c\notin\{0,c_0\}$.} Now $t\ne0$ and, if we put $\lambda=c/t\ne0$, condition \eqref{eq:pencil} says that the matrix $A-\lambda D$ has a non-zero kernel. To study when this happens, we observe that, for each $\lambda\ne0$, the map $D\mapsto A-\lambda D$ is an affine bijection of $\mathcal D$ onto the affine space $\mathcal Y=\{Y:\ Y\pi=b\}$, so that it is enough to bound the dimension of the set $\mathcal R_b$ of rank-deficient matrices $Y\in\mathcal Y$. If $Yx=0$ with $x\ne0$, then $x$ is not proportional to $\pi$, because $Y\pi=b\ne0$; and, once a line $[x]\ne[\pi]$ is fixed, the conditions $Yx=0$ and $Y\pi=b$ are $2N$ independent affine conditions, which define an affine space of dimension $Nm-2N$. Letting $[x]$ range over the projective space, of dimension $m-1$, we obtain
\[
\dim\mathcal R_b\le(m-1)+Nm-2N=\dim\mathcal Y-(N-m+1).
\]
We now consider the semialgebraic set $\mathcal S=\{(\lambda,D)\in(\mathbb R\setminus\{0\})\times\mathcal D:\ A-\lambda D\in\mathcal R_b\}$ of the exceptional pairs. By the previous bound, its fibres over each $\lambda$ have dimension at most $\dim\mathcal D-(N-m+1)$, and, since the parameter $\lambda$ adds one dimension, $\dim\mathcal S\le\dim\mathcal D-(N-m)$; consequently, its projection onto $\mathcal D$, which is the set of the $D$ that are exceptional for some level, has dimension at most $\dim\mathcal D-(N-m)$, which is smaller than $\dim\mathcal D$ because $N>m$.

In this last step we have used three standard facts on semialgebraic sets \cite[Sections~2.8 and~9.3]{BCR}: a semialgebraic set whose fibres over a semialgebraic base of dimension $e$ all have dimension at most $d$ has dimension at most $d+e$ (a consequence of Hardt's triviality theorem \cite{Hardt1980}); the dimension does not increase under projection; and the closure of a semialgebraic set has the same dimension as the set. In particular, a semialgebraic subset of $\mathcal D$ of dimension smaller than $\dim\mathcal D$ has a closure with empty interior and Lebesgue measure zero.

It is therefore enough to take as $\mathcal G$ the complement of the closure of the union of the exceptional sets of the last two cases, which is open and dense and whose complement has measure zero. For every $D\in\mathcal G$, no level other than $c_0$ admits an insensitive distribution, and at the level $c_0$ the only one is $\pi$. \qed


\end{document}